\documentclass[12pt]{article}
\author{Shashi Chourasiya, Neea Paloj\"{a}rvi\footnote{Supported by the Finnish Cultural Foundation.}\, and Tim Trudgian\footnote{Supported by Australian Research Council Discovery Project DP240100186.} \\
School of Science, UNSW Canberra, Australia \\
s.chourasiya@unsw.edu.au \quad\quad n.palojarvi@gmail.com\\ timothy.trudgian@unsw.edu.au }
  \title{Arithmetic sums and a zero-density estimate}
\usepackage{indentfirst}
\usepackage{url}
\usepackage{enumerate}
\usepackage{amsthm}
\usepackage{amsmath,mathrsfs}
\usepackage{comment}
\usepackage{fullpage}
\usepackage{amssymb}
\usepackage{booktabs}

\newtheorem{thm}{Theorem}

\newtheorem{remark}{Remark}

\newtheorem{theorem}{Theorem}[section]
\newtheorem{lemma}[theorem]{Lemma}
\numberwithin{equation}{section}
\usepackage{graphicx}
\usepackage{etoolbox}
\apptocmd{\thebibliography}{\setlength{\itemsep}{3pt}\setlength{\parskip}{0pt}}{}{}

\begin{document}
\maketitle
\begin{abstract}
\noindent
We revisit Ingham's zero-density estimate for the Riemann zeta-function $\zeta(s)$. Central to this proof is an estimate for a restricted sum of the M\"{o}bius function. We refine this estimate, and other aspects of the argument, to give an improved explicit bound on $N(\sigma, T)$, the number of zeroes $\rho$ of $\zeta(s)$ with $\beta\geq \sigma$ and $0< \gamma\leq T$. 
\end{abstract}

\section{Introduction}\label{leubald}
\noindent
Let $\zeta(s)$ denote the Riemann zeta-function, and let $N(\sigma, T)$ denote the number\footnote{Almost all of the work in this article was completed before the announced proof of RH. The methods outlined here may be of interest when zero-density estimates are generalised to higher-order $L$-functions. Thus, the article itself still has some independent interest.} of zeroes $\rho = \beta + i\gamma$ of $\zeta(s)$ for which $\beta\geq \sigma$ and $0<\gamma\leq T$. Many applications in number theory require estimates for $N(\sigma, T)$, especially those for which this quantity shrinks sufficiently rapidly as $\sigma \rightarrow 1$. We wish to examine numerically explicit bounds on $N(\sigma, T)$. See Chapter 9 in \cite{Titchmarsh} for a thorough history on $N(\sigma, T)$, and \cite[\S 1]{ShashiAleks} for a discussion on explicit estimates. 


The estimate we focus on in this article is by Ingham \cite{Ingham}, namely, that if $\zeta(1/2 + it) \ll t^{c + \epsilon}$ then $N(\sigma, T)\ll T^{(2 + 4c)(1-\sigma)} \log^{5} T.$ Ramar\'{e} \cite{Ram2016} and Kadiri, Lumley, and Ng \cite{Kadiri} proved explicit versions of this, with the additional refinement of replacing $5$ in the exponent of $\log T$ by $5-2\sigma$. We follow the argument given by \cite{Kadiri} closely.



Below we list the key ingredients in the proof in \cite{Kadiri}, and the subsequent refinements we invest in this article
\begin{enumerate}
\item The height to which the Riemann hypothesis has been verified. We use Platt and Trudgian \cite{PTRH} updating Platt \cite{PlattRH}.
\item Explicit bounds for $|\zeta(1/2 + it)|$. We use both Patel and Yang \cite{PatelYang} and Hiary \cite{H2016} depending on the size of $t$.
\item An explicit version of the Phragm\'{e}n--Lindel\"{o}f  principle applied to $\zeta(s)$. We use Fiori \cite{Fiori} (see also \cite{TrudgianS2}) updating Rademacher \cite{Rademacher}.
\item A mean-value result for Dirichlet polynomials. We use Chourasiya and Manna \cite{ShashiRiddhi} updating Ramar\'{e} \cite{Ram2016} and Preissmann \cite{Price}.
\item \label{chips} Bounds on a certain arithmetical sum. We develop this below, and use it to replace Cully-Hugill and Trudgian \cite{CT}.
\end{enumerate}

In passing we note a minor improvement on \cite{Kadiri} using some of the other points above has been achieved by Cully-Hugill and Johnston \cite{CJ}. They use point 1 and Cully-Hugill and Trudgian's result\footnote{See also Johnston and Yang \cite{DJAY}. These results can be improved slightly by using $|\zeta(1/2 + it)|\leq 0.611 t^{1/6} \log t$ for $t\geq 3$, as announced in \cite{Revers} by Revers. Therefore, only should obtain a slight improvement on the results in \cite{DJAY} and even over \cite{CJ}. This potential improvement is echoed in \cite{FHS}.}  \cite{CT} for point 5.

Our main focus in this article is to improve point \ref{chips} above.
Let $\mu(n)$ denote the M\"{o}bius function, and denote
\begin{equation}
\label{def:lambda}
     \lambda_X(n):=
     \begin{cases}
     \sum\limits_{\substack{d\mid n\\ d \leq X}} \mu(d) &\text{if } n>X \\
     0 &\text{if } n\in[1,X].
     \end{cases}
\end{equation}
Estimates on $S(x, X):= \sum_{n\leq x}\lambda_{X}(n)^{2}$ play a critical role in proofs of Ingham's result. Ignoring the range of $n$, we have, trivially, that 
\begin{equation}\label{trial}
|\lambda_{X}(n)| \leq \sum_{\substack{d\mid n\\ d \leq X}}|\mu(d)| \leq \sum_{d|n} |\mu(d)| = 2^{\omega(n)},
\end{equation}
where $\omega(n)$ denotes the number of distinct prime factors of $n$. Previous work used  the observation that $2^{\omega(n)} \leq d(n)$, where $d(n)$ denotes the number of divisors of $n$. One could therefore bound $S(x, X)$ above by $\sum_{n\leq x} d^{2}(n)$. Kadiri, Lumley, and Ng used a result that was improved by Cully-Hugill and Trudgian \cite{CT}, who gave an explicit, and asymptotically correct, bound for $\sum_{n\leq x} d^{2}(n)$. Small improvements to this could be achieved using results from \cite{Tudzi} or \cite{PalojarviTudzi}, but we pursue a different path here.

We note two main inefficiencies in moving from (\ref{def:lambda}) to (\ref{trial}) in order to bound $S(x, X)$. The first is that the inequality $2^{\omega(n)}\leq d(n)$ is only sharp on square-free $n$; moreover, the restriction $d\leq X$ has been completely removed. The second observation is that the coefficients $\lambda_{X}(n)$ are zero for $1\leq n \leq X$ and then jump suddenly: with greater care we can attenuate this jump. We address both of these observations in this article. Our main result is the following theorem.

\begin{theorem}\label{bellini}
Let $
H_0=3\cdot10^{12},
1002\leq H\leq H_0,$
and suppose that $T\geq H_0$. Then
\begin{equation*}
N(\sigma,T)
\leq
\mathcal K_3
T^{\frac{109}{41}(1-\sigma)}
(\log T)^{2},
\end{equation*}
where
 $\mathcal K_3$ is defined in \eqref{K3}.
\end{theorem}

Here, we obtain $\mathcal K_3 \leq 3273.19$,
$618.6700$, $349.1365$, $194.9341$, and $144.9840$
for $\sigma=0.60$, $0.75$, $0.80$, $0.85$, and
$0.875$, respectively. Further numerical values
are given in Table~\ref{tab:refined-ZDE}.

Theorem~\ref{bellini} improves upon the estimate of
Kadiri, Lumley, and Ng~\cite{Kadiri} asymptotically
by a factor of order
$T^{(1-\sigma)/123}(\log T)^{3-2\sigma}$.
To illustrate the numerical improvement, at
 $\sigma=0.85$ and $T=10^{13}$,
the estimate in \cite{Kadiri} gives
\[
N(0.85,10^{13})\leq 1.058\cdot10^{11},
\]
whereas our estimate gives
\[
N(0.85,10^{13})\leq 2.670\cdot10^{10},
\]
an improvement by a factor of approximately four.
More general versions of Theorem~\ref{bellini},
together with sharper numerical estimates and
the corresponding choices of parameters, are
presented in \S\ref{mikado}.

The outline of our article is as follows. In \S \ref{jury} we estimate sums involving $4^{\omega(n)}$. In \S \ref{sec:Goal2} we estimate restricted sums of $\mu(n)$. In \S \ref{mikado} we apply our results to zero-density estimates, and prove, amongst other things, Theorem \ref{bellini}. 

\section{Estimating sums of $4^{\omega(n)}$}\label{jury}
We first note that, instead of applying the triangle inequality as in (\ref{trial}), we can make use of the following result by \cite{Bruijn} and \cite{Erdos} (see also the first page in \cite{Dress}), namely
\begin{equation}
\label{eq:2omegan}
   \left| \sum_{\substack{d \mid n \\ d \leq X}} \mu(d) \right|\leq \sqrt{\frac{2}{\pi}} \frac{2^{\omega(n)}}{\sqrt{\omega(n)}},
\end{equation}
meaning that we can estimate
\begin{equation}
\label{eq:4omegan}
    \sum_{n\leq x} \lambda_X(n)^2 \leq \frac{2}{\pi}\sum_{n\leq x} \frac{4^{\omega(n)}}{\omega(n)}.
\end{equation}

Our first plan of attack is provide an estimate $\sum_{n\leq x} 4^{\omega(n)}$ that is explicit and asymptotically sharp: this is similar in spirit to the work done by \cite{CT} on sums of $d^{2}(n)$. We shall then finesse this to obtain an estimate for the sum in (\ref{eq:4omegan}). 

To show that our estimate that we shall derive in \S \ref{yeoman} is asymptotically sharp, we note that Selberg \cite{Selberg} showed that for large $x$ we have
\begin{equation}\label{goobish}
\sum_{n\leq x} 4^{\omega(n)} = c x (\log x)^{3} + O(x (\log x)^{2}), \qquad
c = \frac{1}{6} \prod_{p} \left( 1 - \frac{6}{p^{2}} + \frac{8}{p^{3}} - \frac{3}{p^{4}}\right) = 0.019147\ldots.
\end{equation}
In fact, Selberg proved much more than this --- see also Tenenbaum \cite[p.\ 201]{Tenenbaum}.

As discussed in \cite{TQ}, one can use the hyperbola method to obtain a bound on sums of $4^{\omega(n)}$. However, care must be taken to keep the error terms small. We obtain a bound on $\sum_{n\leq x} 4^{\omega(n)}$ and use this to give a relatively sharp bound for the sum on the right in (\ref{eq:4omegan}).

\subsection{Bound on $\sum_{n\leq x} 4^{\omega(n)}$}\label{yeoman}
Let $S(x) = \sum_{n\leq x} 4^{\omega(n)}$, and let $d_{4}(n)$ denote the number of ways of writing $n$ as a product of 4 positive integers. Since $4^{\omega(n)} \leq d_{4}(n)$, and since we know from (\ref{goobish}) that $S(x)$ is of the same order of magnitude as the average order of $d_{4}(n)$, we can proceed in the following standard fashion. We shall write the Dirichlet convolution\footnote{We note, in passing, that we could use the explicit version of the Dirichlet hyperbola method given by Ramar\'{e} \cite{Ram}, with minor corrections as noted in \cite{Platt}, but this requires writing $(a *b)(n)$, where the partial sums of $a$ and $b$ grow like $\log^{2} x$. Hence, one could do this with $d(n)/n * d(n)/n$, and then convolute \textit{this} with $h(n)$, but as noted in \cite{TQ}, this leads to an explosion in the size of the lower order terms.}
\begin{equation}\label{stump}
4^{\omega(n)} = (d_{4} * h)(n),
\end{equation}
and solve for the function $h(n)$, by comparing Euler products. For more on this approach see, e.g.\ \cite{MMT}. 
From  (\ref{stump}) we see that   $h(n)$ is the multiplicative function defined by
\begin{equation*}\label{bat}
h(1) = 1,\quad h(p) = 0, \quad h(p^{2}) = -6, \quad h(p^{3}) = 8, \quad h(p^{4}) = -3, \quad h(p^{\alpha}) = 0, \quad (\alpha\geq 5).
\end{equation*}
It follows that $H(s) := \sum_{n\geq 1} h(n)n^{-s}$ converges for $\sigma > 1/2$. Our plan is to explicit bounds for sums of $d_{4}(n)$ to derive a good upper bound for $S(x)$. We have from (\cite{CT}) that 
\begin{equation}\label{pad}
\sum_{n\leq x} d_{4}(n) = c_{1} x\log^{3} x + c_{2} x\log^{2} x + c_{3} x\log x + c_{4} x + \vartheta(c_{5} x^{3/4}\log x),
\end{equation}
valid for all $x\geq 1$, where the $c_{i}$ are specific constants (given in (\cite{CT}), and where $\vartheta$ denotes a number of absolute value at most unity. The result there is valid for $x\geq 2$: if we keep the coefficients the same but change $c_{4}$ to $4$, then the result holds for all $x\geq 1$. By (\ref{stump}) we have
\begin{equation}\label{bail}
S(x) = \sum_{b} h(b) \sum_{a\leq x/b} d_{4}(a).
\end{equation}
We shall use the result in (\ref{pad}) to bound the inner sum in (\ref{bail}). Note that the presence of the $\vartheta(\cdot)$ means that we lose control of the sign of $h(n)$. To accommodate this, define $H^{*}(s) = \sum_{n\geq 1} |h(n)|n^{-s}$. A routine, but tedious, calculation gives

\begin{equation}\label{crease}
S(x) = d_{1} x\log^{3} x + d_{2} x\log^{2} x + d_{3} x\log x + d_{4} x + \vartheta(d_{5} x^{3/4}\log^{2} x),
\end{equation}
where
\begin{equation}\label{pitch}
\begin{split}
d_{1} &= c_{1}H(1), \quad d_{2} = c_{2}H(1) + 3 c_{1}H'(1), \quad d_{3} = 3c_{1}H''(1) + 2 c_{2} H'(1) + H(1)c_{3}\\
d_{4} &= c_{1}H'''(1) + c_{2} H''(1) + c_{3}H'(1) + c_{4}H(1) , 
\quad d_{5} = c_{5}(H^{*}(3/4) - H'^{*}(3/4))/\log x_{0}, 
\end{split}
\end{equation}
for $x\geq x_{0}$.

We point out that $H'^{*}(3/4)<0$. While we will compute $H(s)$ and its derivatives at $1$, as well as the required values for $H^{*}(s)$, and hence will have a full version of (\ref{pitch}), we note that such a large expression is unlikely to be useful in practice. Also, echoing the remarks from \cite{TQ}, the lower order terms increase in size substantially. As such, and since we would like our result to have maximal utility, we will truncate (\ref{crease}) after the second term, and estimate the constants for $x\geq x_{0}$. We choose $x_{0} = 10^{8}$, since it is relatively easy to compute $S(x)$ for $x\leq x_{0}$, and to check that our estimate holds there as well.  To ensure that the final result holds for all $x\geq 1$ we simply add 10. This gives us
\begin{thm}\label{helmet}
For all $x\geq 1$ we have
\begin{equation}\label{field}
|S(x) - e_{1} x\log^{3} x|\leq 1.23 x\log^{2} x + 10,
\end{equation}
where $e_{1}=H(1)/6 = 0.0191\ldots$ and $H(1)=\sum_{n\geq 1}h(n)/n$ is as in \eqref{gully}. 
\end{thm}
We remark that the proof actually shows that $S(x) - e_{1} x\log^{3} x \sim e_{2} x \log^{2} x$, where $e_{2} = 0.35\ldots$. This shows that (\ref{field}) cannot be improved by too much. Ultimately, when we apply this to our problem, $x$ will be very large. Therefore, while working an asymptotically correct explicit estimate in (\ref{field}) is possible, and potentially interesting for future work, it is not necessary for our purposes.

The bulk of the proof involves estimating Euler products: this gives the values of $H(1)$, and the higher derivatives, to high precision. Given that the values of $c_{i}$ are known exactly, once we have the values of $H(s)$ we can proceed immediately to a proof of Theorem \ref{helmet}.

Let $Q(p) = 1 - 6p^{-2} + 8p^{-3} - 3p^{-4}$ so that $H(1) = \prod_{p} Q(p)$. We shall choose a large $K$  and compute $\prod_{p<K}Q(p)$. What remains is to estimate the tail $\prod_{p\geq K} Q(p)$. While there are many ways to do this, we opt for the following, inspired by \cite{HBSP} which is relatively easy to follow, and numerically robust enough for our purposes. First observe (either numerically, or by taking a binomial expansion) that
\begin{equation*}\label{glove}
1 - 6x^{2} + 8x^{3} - 3x^{4} > (1-x^{2})^{6}, \quad (0<x<1).
\end{equation*}
We therefore have that
\begin{equation*}\label{boot}
\prod_{p\geq K} Q(p) \geq \prod_{p\geq K} (1-p^{-2})^{6} \geq \prod_{n\geq K} (1-n^{-2})^{6} = (1-K^{-1})^{6},
\end{equation*}
since the product over $1-n^{-2}=(n+1)(n-1)/n^2$ telescopes. We therefore have, for any $K$, that $H(1)/\prod_{p<K} Q(p) \in ((1-K^{-1})^{6}, 1)$, which gives us our desired upper and lower bounds. Choosing $K=10^{6}$ gives us that 
\begin{equation}\label{gully}
H(1) \in (0.114833, 0.11488405),
\end{equation} 
which is enough to estimate $e_{1}$ to the desired accuracy in the theorem.

For the derivatives of $H(s)$ evaluated at $s=1$ we use logarithmic differentiation, and the fact that we have already computed $H(1)$. Thus 
\begin{equation}\label{cover}
H'(1) = H(1) \frac{d}{ds} \log H(s)|_{s=1}.
\end{equation} 
Taking the logarithm of the product gives us a sum of logarithms, which is easy to estimate given that 
$$
H(s)=\prod_p \left(1 - 6p^{-2s} + 8p^{-3s} - 3p^{-4s}\right).
$$ 
We have
\begin{equation}\label{thigh}
\frac{d}{ds} \log H(s) = \sum_{p} \frac{12\log p}{(3+ p^{s})(p^{s}-1)}:= \sum_{p} R(p).
\end{equation}
The series on the right of (\ref{thigh}) clearly converges when $s=1$. For a large $L$ we shall write this as $\sum_{p<L} R(p) + \sum_{p\geq L} R(p)$, compute the former, and estimate the latter. While we could use explicit estimates for the prime number theorem and partial summation, we opt for the following simpler approach, which is strong enough for our purposes.

First, we remove the logarithmic contribution by writing, for a triple of positive numbers $\alpha, C,$ and $p_{0}$,
\begin{equation}\label{square}
\frac{12\log p}{p^{2} + 2p - 3} \leq \frac{C}{p^{\alpha}}, \quad (p\geq p_{0}, \quad 1<\alpha< 2).
\end{equation}
If we have that $p_{0}<L$ then we can use the right side of (\ref{square}) in summing our tail piece. Indeed note that
\begin{equation}\label{umpire}
\sum_{p\geq L}p^{-\alpha} \leq \sum_{n\geq L}n^{-\alpha} < \int_{L-1}^{\infty} t^{-\alpha}\, dt = \frac{1}{(\alpha-1)(L-1)^{\alpha -1}}.
\end{equation}

 This could be done for different values of $\alpha$, but, for simplicity, and since the sums converge quickly in any case, we choose $\alpha = 3/2$. It is easy to check that 
$$f(p):= \frac{12p^{3/2}\log p}{p^{2} + 2p - 3}$$
is decreasing for all $p\geq13$. 
Hence, provided that $L\geq13$ we have $C = f(L)$ in (\ref{square}). This, combined with (\ref{umpire}) shows that 
\begin{equation}\label{fine}
\sum_{p\geq L} R(p) \leq \frac{24 L^{3/2} \log L}{(L-1)^{1/2}(L^{2} + 2L -3)}.
\end{equation}
We combine (\ref{fine}) with (\ref{cover}) with the bounds in (\ref{gully}), and take $L=10^{7}$ to show that
\begin{equation*}\label{keeper}
H'(1) \in (0.54946, 0.54975).
\end{equation*}
The calculation of $H''(1)$ and $H'''(1)$ proceeds similarly. We have
\begin{equation*}\label{sweeper}
H''(1) \in(0.9003, 0.9025), \quad
H'''(1) \in(-5, -3).
\end{equation*}

The calculation of $H^{*}(s)$ is a little different. The convergence of the series is less rapid, and hence it is harder to give good precision on the values of $H^{*}(s)$. Nevertheless, what we have below suffices for our purposes.
We end up with
\begin{equation*}\label{midwicket}
H^{*}(3/4) \in (109, 120), \quad 
H'^{*}(3/4) \in (-1400, -2000).
\end{equation*}

\subsection{Bounding sums of $4^{\omega(n)}/\omega(n)$}\label{patience}
Now that we have bounds on $S(x) = \sum_{n\leq x} 4^{\omega(n)}$ we seek to bound $T(x):= \sum_{n\leq x} 4^{\omega(n)}/\omega(n)$ occurring in (\ref{eq:4omegan}). Since the average order of $4^{\omega(n)}$ is $\log^{3} x$, and since the average value of $\omega(n)$ is $\log\log n$ it seems likely that $T(x) \asymp x\log^{3}/\log\log x$. We prove an upper bound of this shape below. Write 
\begin{equation}\label{utopia}
T(x) = 1 +  \sum_{k\geq 1} \frac{4^{k} \pi_{k}(x)}{k},
\end{equation} 
where  $\pi_{k}(x)$ is defined as the number of $n\leq x$ for which $\omega(n) = k$.

An old result by Landau is that 
$$\pi_{k}(x) \sim \frac{x(\log\log x)^{k-1}}{(k-1)! \log x}.$$
This was made explicit by Bayless and Kinlaw in \cite{Bayless2} and refined further by the same authors and Klyve in \cite{Bayless3}. The results (rounded up to two decimal places) are
\begin{equation}\label{gondoliers}
\pi_{k}(x) \leq \frac{1.1x(\log\log x+ 1.12)^{k-1}}{(k-1)! \log x},
\end{equation}
valid for $x\geq 360362$ for $k=1$; for $x\geq 65569$ for $k=2$ and for $x\geq 3$ for all $k\geq 3$.

Using (\ref{gondoliers}) in (\ref{utopia}) and using the Taylor series expansion of $e^{y}$ we see that
\begin{equation}\label{vincenzo}
T(x) \leq \frac{1.1x }{(\log x)(\log\log x + 1.12)} \left( \exp( 4 \log\log x + 4.48) -1\right),
\end{equation}
for all $x\geq 360362$.
Throwing away the $-1$ and the $1.12$ in (\ref{vincenzo}) shows that
\begin{equation*}\label{limited}
T(x) \leq \frac{98 x \log^{3} x}{\log\log x}.
\end{equation*}
This is initially valid for $x\geq 360362$; a quick computation shows that it remains valid for all $x\geq 3$. This is unlikely to be useful since our `trivial' bounds of $T(x)\leq S(x)$ is better unless $x$ is exceptionally large.

Instead we proceed with more modest goals. Given some $K\geq 1$, write
\begin{equation}\label{duke}
\begin{split}
T(x) &= 1 + \sum_{k\leq K} \frac{4^{k} \pi_{k}(x)}{k} + \sum_{k\geq K+1}  \frac{4^{k} \pi_{k}(x)}{k}\\
&\leq  1 + \sum_{k\leq K} \frac{4^{k} \pi_{k}(x)}{k} + \frac{1}{K+1}\sum_{k\geq K+1}  4^{k} \pi_{k}(x)\\
&=   1 + \frac{S(x)}{K+1}  + \sum_{k\leq K} 4^{k} \pi_{k}(x)\left(\frac{1}{k} - \frac{1}{K+1}\right).
\end{split}
\end{equation}
We aim at using our explicit bound for $S(x)$ in (\ref{duke}) and then, by choosing a $K$, we hope to balance the savings. Choosing $K=2$ and using the bound from (\ref{gondoliers}) shows that $T(x) \leq 0.007x\log^{3} x$ for all $x\geq 10^{6}$. A short computation shows that this continues for $x\geq 161$. The proves the following lemma.

\begin{lemma}
\label{lemma:Tx}
    For all $x \geq 161$, we have    \begin{equation*}
        T(x)\leq 0.007x\log^{3} x.
    \end{equation*}
    \end{lemma}

By adding in lower order terms we can ensure that the result holds for all $x\geq 1$. Indeed, we can show
\begin{equation}\label{gaetano}
T(x)\leq 0.007x\log^{3} x+ 1.4x\log x + 40, \quad x\geq 1.
\end{equation}
While we do not make use of  (\ref{gaetano}), we note that an asymptotically correct explicit bound should be possible to obtain, and is likely to be of its own, independent interest. Indeed, work in progress by Dudek and Thomas \cite{UQ} establishes the correct asymptotic result.

\subsection{Bounding sums of $2^{\omega(n)}/\sqrt{\omega(n)}$}

We remember from Introduction that one goal is to estimate sums over M\"obius functions, and by \eqref{eq:2omegan} we can do that by considering sums over $2^{\omega(n)}/\sqrt{\omega(n)}.$ Indeed, we want to do something similar we did with $4^{\omega(n)}/\omega(n)$ in the previous section. Here we list some lemmas that we need to employ in order to do that. The first is asymptotically correct up to the leading constant.

\begin{lemma}
\cite[Lemma 12]{TQ}
\label{lemma:sum2omega}
    For all $x\geq 1$, we have
    \begin{equation*}
        \sum_{n \leq x} 2^{\omega(n)}\leq \frac{6x\log{x}}{\pi^2}+0.787x+8.14x^{2/3}-0.3762.
    \end{equation*}
\end{lemma}

While many bounds exist for $\pi(x)$, the number of primes not exceeding $x$, we choose the following one by Dusart for its simplicity.

\begin{lemma}
    \cite[Corollary 5.2]{Dusart}
    \label{lemma:primeN}
    For all $x>1$, we have
    \begin{equation*}
        \pi(x)\leq \frac{x}{\log{x}}\left(1+\frac{1.2762}{\log{x}}\right).
    \end{equation*}
\end{lemma}


Combining the previous two results leads to the main result of this section.
\begin{lemma}
\label{lemma:2omeganSqrt}
Assume $x\geq 10^9$. Then, we have
\begin{equation*}
    \sum_{n\leq x} \frac{2^{\omega(n)}}{\sqrt{\omega(n)}} <\frac{2\sqrt{3}x\log{x}}{\pi^2}+0.51x.
\end{equation*}
\end{lemma}

\begin{proof}
As in \eqref{duke}, we can write
\begin{align*}
    \sum_{n\leq x} \frac{2^{\omega(n)}}{\sqrt{\omega(n)}} &=1+\sum_{k \leq K} \frac{2^k\pi_k(x)}{\sqrt{k}}+\sum_{k \geq K+1} \frac{2^k\pi_k(x)}{\sqrt{k}} \\
    &\leq 1+\sum_{k \leq K} \frac{2^k\pi_k(x)}{\sqrt{k}}+\frac{1}{\sqrt{K+1}}\sum_{k \geq K+1} 2^k\pi_k(x).
\end{align*}
We denote $S_2(x):=\sum_{n\leq x} 2^{\omega(n)}$ and the right-hand side is at most
\begin{equation}\label{gioacchino}
    1+\frac{S_2(x)}{\sqrt{K+1}}+\sum_{k \leq K} 2^k \pi_k(x)\left(\frac{1}{\sqrt{k}}-\frac{1}{\sqrt{K+1}}\right).
\end{equation}
Choosing $K=2$, we see that the $k=2$ term in the sum in (\ref{gioacchino}) is negative. Discarding this, and applying Lemmas \ref{lemma:sum2omega} and \ref{lemma:primeN}, and taking $x\geq 10^{9}$ establishes the result.
\end{proof}

\section{Estimating restricted M\"{o}bius sums}
\label{sec:Goal2}

In this section, we aim to estimate sums $\sum_n \lambda_X(n)^2/n^\tau$ and $\sum_n |\lambda_X(n)|/n^\tau$ , where $\lambda_X$ is as in \eqref{def:lambda} and $\tau>1$. The main idea is that the coefficients $\lambda_X(n)$ are relatively small if $n$ is between two small consecutive multiples of $X$. This has already been explored by Ramar\'{e} \cite{Ram2016} and in more detail by  Farzanfard \cite{Ghoul}  for $n\in[aX,bX]$ for $b\leq 5$. First, we will proof a lemma for a sum related to the coefficients $\lambda_X(n)$, and then estimate the actual sum.

\begin{lemma}
\label{lemma:sumMu}
Let $n\geq m\geq 5$. Then 
\begin{equation}
\label{eq:muSum}
    \left|\sum_{\substack{1\leq d \leq m \\ d \mid n}} \mu\left(\frac{n}{d}\right)\right| 
    \leq \begin{cases}
    \kappa(m) &\text{if } m \leq 28 \text{ and } m\in\mathbb{Z}, \\
    m-22 &\textit{if } m >28,
    \end{cases}
\end{equation}
    where $\kappa(m)$ is as in Table \ref{table:kappam}.
\end{lemma}

\begin{table}[h!]
\centering
\begin{tabular}{ |c|c| } 
 \hline
 $m$ & $\kappa(m)$  \\ \hline
 $6$ & $1$  \\ \hline
 $5, 7, 8, 9, 10$ & $2$  \\ \hline
 $11, 12, 15, 16$ & $3$ \\ \hline
 $13, 14, 17, 18$ & $4$ \\ \hline
 $19, 20, 21, 22$ & $5$ \\ \hline
 $23, 24, 25, 26, 27, 28$ & $6$ \\ \hline
\end{tabular}
\caption{Values $m$ and $\kappa(m)$ if $5\leq m \leq 28$.}
\label{table:kappam}
\end{table}

\begin{proof}
The values in Table \ref{table:kappam} follow by carefully considering different cases of potential divisors of $n$. For example, let us consider the case $m=12$ and start with the case where $n$ is square-free. The potential divisors of $n$ in $[1,12]$ are $1$, the primes $2, 3, 5, 7$ and $11$ and products of two primes $6$ and $10$. If none of the aforementioned primes divides $n$, then the left-hand side of \eqref{eq:muSum} is $1$. If exactly one   $p \in \{2, 3, 5, 7, 11 \}$ divides $n$, then the left-hand side of \eqref{eq:muSum} equals to $\mu(n)+\mu(n/p)=0$. Because of the previous observation, if two primes divide $n$, then the left-hand side of \eqref{eq:muSum} is at most $1$. Hence, if three or four of the primes $2, 3, 5, 7$ or $11$ divide $n$, then the left-hand side of \eqref{eq:muSum} is at most $3$. Equality is obtained when the primes in $[1,12]$ that divide $n$ are $3,5,7$ and $11$. Finally, if all of the primes $2, 3, 5, 7$ and $11$ divide $n$, then also $6$ and $10$ divide $n$, and the left-hand side of \eqref{eq:muSum} is $2$.

Now consider the case where $m=12$ and $n$ is not square-free. If the smallest square that divides $n$ exceeds $12$, then the left-hand side of \eqref{eq:muSum} is $0$. Hence, we only need to consider when $2^2=4$ or $3^2=9$ divide $n$. If $4\mid n$ but $8 \nmid n$, the possible values $d \in [1,12]$ for which $\mu(n/d)\neq 0$ are $2, 4, 6, 10$ and $12$. We notice that $\mu(n/6)=-\mu(n/12)$ and $\mu(n/2)=-\mu(n/4)$, and hence the left-hand side of \eqref{eq:muSum} is at most 1 in this case. If $8 \mid n$, then the sum has at most the terms $\mu(n/4)$, $\mu(n/8)$ and $\mu(n/12)$ left, and hence the left-hand side of \eqref{eq:muSum} is at most 3. Thus we can assume that $4 \nmid n$ but $9 \mid n$. Now we have at most the terms $\mu(n/3)$, $\mu(n/6)$ and $\mu(n/9)$ left, and the result follows. Other values of $m$ can be considered similarly.

If $m>28 $, then by the first estimate in \eqref{eq:muSum} we have
\begin{equation*}
    \left|\sum_{\substack{1\leq d \leq m \\ d \mid n}} \mu\left(\frac{n}{d}\right)\right|  \leq \left|\sum_{\substack{1\leq d \leq 28 \\ d \mid n}} \mu\left(\frac{n}{d}\right)\right|+\left|\sum_{\substack{29\leq d \leq m \\ d \mid n}} \mu\left(\frac{n}{d}\right)\right| \leq 6+m-28= m-22,  
\end{equation*}
which proves the second estimate.
\end{proof}

Next, we mention a result  used to estimate sums of type $\sum_n \lambda_X(n)^2/n^\tau$ and $\sum_n |\lambda_X(n)|/n^\tau$. We simplify \cite[Theorem 1.2]{RamareZA} so that for all $0 \leq \varepsilon \leq 1/100$ and $X\geq 3\cdot10^{12}$ we have
\begin{equation*}
\sum_{a,b \leq X} \frac{\mu(a)\mu(b)}{[a,b]^{1+\varepsilon}} \leq 0.5936 .
\end{equation*}
The constant $0.5936 $ can be improved if we assume $X$ to be larger. This means that \cite[Lemma 5.5]{Ram2016} can be stated  for all $X \geq 10^{12}$, $\sigma \in(1,1.01]$ in the form 
\begin{equation}
\label{eq:RamZAUpdate}
\sum_{n \geq 1} \frac{\lambda_X(n)^2}{\sigma n^\sigma}\leq 0.5936 \frac{e^{\gamma(\sigma-1)}}{\sigma(\sigma-1)}.
\end{equation}

Next, we will prove the two main result for this section. 

\begin{lemma}
\label{lemma:sumlambdaXlog}
Let $\delta>0$, 
$X\geq \max\{3\cdot10^{12},\exp(100\delta)\}$ and $\gamma$ denote Euler's constant. We have
\begin{align}
\label{eq:nlogXdelta}
    &\sum_{n \geq 1} \frac{\lambda_X(n)^2}{n^{1+\frac{\delta}{\log{X}}}}  \leq \frac{0.5936 e^{\frac{\gamma \delta}{\log{X}}}}{\delta}\log{X}
\end{align}
and 
\begin{equation*}
\label{eq:lambda2delta}
    \sum_{n \geq 1} \frac{\lambda_X(n)^2}{n^{2+\frac{2\delta}{\log{X}}}}  < \left(\frac{0.5936 e^{\delta(\frac{\gamma}{\log{X}}+1)}}{\delta}+0.3700\right)\frac{\sqrt{\log{X}}}{e^{2\delta}X}.
\end{equation*}
\end{lemma}

\begin{proof}
A direct application of \eqref{eq:RamZAUpdate} gives estimate \eqref{eq:nlogXdelta}. 

Next, we will note how we can estimate the terms $\lambda_X(n)^2$ using Lemma \ref{lemma:sumMu}. Assume that $m \geq 5$ is an integer and $n \in [mX, (m+1)X)$. Then, we have
\begin{equation*}
    \lambda_X(n)=
   -\sum\limits_{\substack{1\leq d \leq m \\ d \mid n}} \mu\left(\frac{n}{d}\right)
\end{equation*}
that is exactly the term we estimated in Lemma \ref{lemma:sumMu}.

We now prove the claim. The idea is to split up the sum and apply the derived sharper estimates for $\lambda_X(n)^2$ when $n$ is a small multiple of $X$. Hence, we write
\begin{equation}
\label{eq:sumlambdaX2sigma}
    \sum_{n \geq 1} \frac{\lambda_X(n)^2}{n^{2+\frac{2\delta}{\log{X}}}}=\left( \sum_{X<n<5X}+\sum_{5X\leq n<29X}+\sum_{n \geq 29X}\right) \frac{\lambda_X(n)^2}{n^{2+\frac{2\delta}{\log{X}}}}.
\end{equation}
Let us now consider each of the sums on the right-hand side of \eqref{eq:sumlambdaX2sigma} separately.

As in the proof of \cite[Lemma 3.4]{Kadiri}\footnote{See also \cite[p.\ 46]{Ghoul}.}, we have
\begin{equation*}
\label{eq:lambda215}
    \sum_{X<n<5X} \frac{\lambda_X(n)^2}{n^{2+\frac{2\delta}{\log{X}}}} \leq \frac{0.605e^{-2\delta}}{X}.
\end{equation*}
Hence, we have estimated the first sum on the right-hand side of \eqref{eq:sumlambdaX2sigma}.

Similarly, the second sum on the right-hand side of \eqref{eq:sumlambdaX2sigma} can be written as
\begin{equation*}
\label{eq:lambda2529}
    \sum_{5X\leq n<29X}\frac{\lambda_X(n)^2}{n^{2+\frac{2\delta}{\log{X}}}}\leq e^{-\frac{2\delta\log(5X)}{\log{X}}}\sum_{5X\leq n<29X}\frac{\lambda_X(n)^2}{n^{2}}.
\end{equation*}
 We will divide the interval $[5X, 29X)$ into sub-intervals $[5X,6X)$, $[6X,7X)$, $[7X,11X)$, $[11X,13X)$, $[13X,15X)$, $[15X,17X)$, $[17X,19X)$, $[19X,23X)$ and $[23X,29X)$, apply the first estimate in Lemma \ref{lemma:sumMu} and the fact that for $a<b$, $a,b\in\mathbb{Z}_+$, we have
\begin{equation*}
    \sum_{aX \leq m < bX} \frac{1}{m^2} \leq \frac{1}{(aX)^2}+\frac{1}{aX}-\frac{1}{bX}.
\end{equation*}
By a direct computation we obtain
\begin{equation}
\label{eq:lambda2529F}
    \sum_{5X\leq n<29 X} \frac{\lambda_X(n)^2}{n^2}\leq \frac{1.378}{X}+\frac{0.672}{X^2}.
\end{equation}

We will consider the last sum on the right-hand side of \eqref{eq:sumlambdaX2sigma} in two different cases: if $\sqrt{\log{X}}\leq 29$ and $\sqrt{\log{X}}>29$. In both cases we have
\begin{align}
    \sum_{n \geq X\sqrt{\log{X}}} \frac{\lambda_X(n)^2}{n^{2+\frac{2\delta}{\log{X}}}} &\leq \left(X\sqrt{\log{X}}\right)^{-1-\frac{\delta}{\log{X}}}\sum_{n \geq X\sqrt{\log{X}}} \frac{\lambda_X(n)^2}{n^{1+\frac{\delta}{\log{X}}}}
    \leq \frac{0.5936 e^{\delta(\frac{\gamma}{\log{X}}-1)}}{\delta X}\sqrt{\log{X}} 
   \nonumber 
\end{align}
by \eqref{eq:nlogXdelta}.
In the case $\sqrt{\log{X}}>29$ we have to also add
\begin{equation*}
\label{eq:lambda29logX}
    \sum_{29X\leq n< X\sqrt{\log{X}}} \frac{\lambda_X(n)^2}{n^{2+\frac{2\delta}{\log{X}}}} \leq e^{-\frac{2\delta\log{(29X)}}{\log{X}}}\sum_{29X\leq n< X\sqrt{\log{X}}}\frac{\lambda_X(n)^2}{n^{2}}. 
\end{equation*}
 Using the second estimate in Lemma \ref{lemma:sumMu}, we have
\begin{align}
    \sum_{29X\leq n<X\sqrt{\log{X}}} \frac{\lambda_X(n)^2}{n^2}&\leq \sum_{m=29}^{\lceil \sqrt{\log{X}}-1 \rceil} (m-22)^2\left(\frac{1}{(mX)^2}+\frac{1}{m(m+1)X}\right) \notag \\
    &\leq \frac{1}{X}\left(\int_{29}^{\sqrt{\log{X}}}\frac{(m-22)^2}{m(m+1)} \, dm +\frac{(\sqrt{\log{X}}-22)^2}{\sqrt{\log{X}}(\sqrt{\log{X}}+1)}\right) \notag \\
    &\quad+\frac{1}{X^2}\left(\int_{29}^{\sqrt{\log{X}}}\frac{(m-22)^2}{m^2} \, dm +\frac{(\sqrt{\log{X}}-22)^2}{\log{X}}\right)\notag  \\
    &\leq \frac{1}{X}\left(1+\frac{1}{X}\right)\left(\sqrt{\log{X}}-28\right). \label{eq:lambda29logXF}
\end{align}

Combining estimates \eqref{eq:sumlambdaX2sigma}--\eqref{eq:lambda29logXF} we obtain
\begin{align*}
    &\sum_{n \geq 1} \frac{\lambda_X(n)^2}{n^{2+\frac{2\delta}{\log{X}}}}  \leq \frac{0.5936 e^{\delta(\frac{\gamma}{\log{X}}-1)}}{\delta X}\sqrt{\log{X}}+ \frac{0.605e^{-2\delta}}{X}+\frac{e^{-\frac{2\delta\log(5X)}{\log{X}}}}{X}\left(1.378+\frac{0.672}{X}\right) \\
    &\quad+
    \begin{cases}
        0 &\text{if } \log{X}\leq 29 \\
        \frac{e^{-\frac{2\delta\log{(29X)}}{\log{X}}}}{X}\left(1+\frac{1}{X}\right)\left(\sqrt{\log{X}}-28\right) &\text{otherwise}.
    \end{cases}
\end{align*}
The result follows when we simplify, and weaken slightly, the previous estimates  using
\begin{equation*}
    -2\delta\frac{\log{(bX)}}{\log{X}} \leq -2\delta, \quad X\geq 3\cdot10^{12}, \quad -e^{\frac{-2\delta\log{(29X)}}{\log{X}}}\leq -e^{-2\delta-\frac{\log{29}}{50}}, \quad \frac{\sqrt{\log{X}}}{X}\leq \frac{\sqrt{\log{(3\cdot10^{12}})}}{3\cdot10^{12}}
\end{equation*}
for all $b\geq 1$, and
\begin{equation*}
\frac{0.605+1.378+0.672/X}{\sqrt{\log{X}}}<\frac{1.983+0.672\cdot10^{-6}/3}{\sqrt{\log{(3\cdot10^{12})}}}<0.3700.
\end{equation*}
\end{proof}

The previous lemma considered the cases $\sum_n \lambda_X(n)^2/n^\tau$ where $\tau\to 1$ or $2$ as $X\to \infty$.  The lemma below considers intermediate values of $\tau$.

\begin{lemma}\label{lambdasquareestim}
    Assume 
    $X \geq 3\cdot10^{12}$.
    Then, we have
    \begin{equation}
    \label{eq:sumPower1}
        \sum_{n>X} \frac{\left|\lambda_X(n)\right|}{n^{\tau}}<\frac{\tau}{(\tau-1)X^{\tau-1}}\left(0.833(\log{X})^{2-\tau}+\frac{1.512}{\tau}+\frac{0.364\log\log{X}}{(\tau-1)(\log{X})^{\tau-1}}\right)
    \end{equation}
    if $\tau \in[1.05,3/2]$,
    and
     \begin{equation}
      \label{eq:lambda2tauLarge}
        \sum_{n>X} \frac{\lambda_X(n)^2}{n^{\tau}} < \frac{Q(X,\tau)}{X^{\tau - 1}},
    \end{equation}
    where 
\begin{equation}
     \label{Qxt}
        Q(X,\tau) = 
        \begin{cases}
            \left(\frac{2^{\tau-1}-1}{3-\tau}(\log{X})^{0.546(3-\tau)}+\frac{7.024(\log{X})^{0.546(3-\tau)}}{\log\log{X}}+\frac{3.261}{\tau-1}\right) &\text{if } \tau\in[1.1,2) \\
            \begin{aligned}
            &\frac{0.028\tau}{\pi (\tau-1) 29^{\tau-1}} \left((\log{(29X)})^3+\frac{3(\log{(29X)})^2}{\tau-1}+\frac{6(\log{(29X)})} {(\tau-1)^2}\right. \\
            &\quad\left. +\frac{6}{(\tau-1)^3}\right)+\frac{1.9901}{(\tau-1)}+\frac{1.5320}{X^{}} 
            \end{aligned}&\text{if } \tau\in[2.1,3).
        \end{cases}
    \end{equation}
    
\end{lemma}

\begin{proof}
The proof follows similar lines as the one in Lemma \ref{lemma:sumlambdaXlog}. Indeed, we divide the sums into three cases and use different bounds for the sum of M\"obius functions in each of them.

Let us first consider the cases $n\in (X,29X)$. Similarly as in \eqref{eq:lambda2529F}, we have
\begin{equation*}
    \sum_{aX\leq n\leq bX} \frac{A}{n^{\tau}} \leq A\left(\frac{1}{(aX)^{\tau}}+\frac{1}{(\tau-1) X^{\tau-1}}\left(\frac{1}{a^{\tau-1}}-\frac{1}{b^{\tau-1}}\right)\right).
\end{equation*}
Thus, we can conclude
\begin{align}
    &\sum_{X<n<29X} \frac{\left|\lambda_X(n)\right|}{n^{\tau}}\leq \left(1+\frac{2}{5^{\tau}}+\frac{1}{6^{\tau}}+\frac{2}{7^{\tau}}+\frac{3}{11^{\tau}}+\frac{4}{13^{\tau}}+\frac{3}{15^{\tau}}+\frac{4}{17^{\tau}}+\frac{5}{19^{\tau}}+\frac{6}{23^{\tau}}\right)\frac{1}{X^{\tau}} \notag \\
    & +\left(1+5^{-(\tau-1)}-6^{-(\tau-1)}+7^{-(\tau-1)}+11^{-(\tau-1)}+13^{-(\tau-1)}-15^{-(\tau-1)}+17^{-(\tau-1)} \right. \notag\\
    &\quad\left.+19^{-(\tau-1)}+23^{-(\tau-1)}-6\cdot29^{-(\tau-1)}\right)\frac{1}{(\tau-1) X^{\tau-1}} \notag\\
    &\leq \frac{1.3039}{(\tau-1) X^{\tau-1}}+\frac{3.1223}{X^{\tau}}, \label{eq:Constants1Power}
\end{align}
for $\tau \in[1.05,3/2]$, and
\begin{equation}
\label{eq:smallntauCases}
    \sum_{X<n<29X} \frac{\lambda_X(n)^2}{n^{\tau}}\leq
    \begin{cases}
        \frac{3.3465}{(\tau-1) X^{\tau-1}}+\frac{7.1776}{X^{\tau}}& \text{if } \tau \in [1.1, 2) \\
        \frac{1.9901}{(\tau-1) X^{\tau-1}}+\frac{1.5320}{X^{\tau}} & \text{if } \tau \geq 2.1.
    \end{cases}
\end{equation}

    Next, we will consider the middle ranges, and we will again start with the case \eqref{eq:sumPower1}. If $\log{X}<29$, then there are no terms in $n \geq 29X$ and $n<X\log{X}$. If $\log{X}\geq 29$, then similarly as in \eqref{eq:lambda29logXF}
     and using the estimate
    \begin{equation*}
        \frac{1}{m^{\tau-1}}-\frac{1}{(m+1)^{\tau-1}}=\frac{(1+m^{-1})^{\tau-1}-1}{(m+1)^{\tau-1}}\leq \frac{2^{\tau-1}-1}{m(m+1)^{\tau-1}}<\frac{2^{\tau-1}-1}{m^{\tau}},
    \end{equation*}
    we have
    \begin{align}
        & \sum_{29X\leq n<X\log{X}} \frac{\left|\lambda_X(n)\right|}{n^{\tau}} \notag\\
        &\leq \sum_{m=29}^{\lceil \log{X}-1\rceil} (m-22)\left(\frac{1}{(mX)^{\tau}}+\frac{2^{\tau-1}}{(\tau-1) m^{\tau}X^{\tau-1}}\right) \notag \\
        &\leq \left(\frac{2^{\tau-1}-1}{(\tau-1) X^{\tau-1}}+\frac{1}{X^{\tau}}\right)\left( \int_{29}^{\lceil \log{X}-1\rceil} \frac{m-22}{m^{\tau}} \, dm+2\left(\frac{\tau-1}{22}\right)^{\tau-1}\tau^{-\tau}\right) \notag\\
        & \leq \frac{\left((2^{\tau-1}-1)(\tau-1)^{-1}+\frac{1}{X}\right) }{(\tau-1)(2-\tau)X^{\tau-1}}\left(\left[\frac{(\tau-1)(m-22)+22}{m^{\tau-1}}\right]_{29}^{\log{X}} \right.\notag \\
        &\quad\left.+2(\tau-1)(2-\tau)\left(\frac{\tau-1}{22}\right)^{\tau-1}\tau^{-\tau}\right). \label{eq:MiddleFirstPowerInt}
    \end{align}
    Since we have assumed $\log{X}\geq 29$ and $\tau \in (1,3/2]$ in this case, we have
    \begin{equation*}
        \frac{22(2-\tau)}{(\log{X})^{\tau-1}}-\frac{7(\tau-1)+22}{29^{\tau-1}} \leq -\frac{29(\tau-1)}{29^{\tau-1}} \text{ and }-\frac{29}{29^{\tau-1}}+(2-\tau)\left(\frac{\tau-1}{22}\right)^{\tau-1}\tau^{-\tau}\leq -5.3441.
    \end{equation*}
   Hence, the right-hand side of \eqref{eq:MiddleFirstPowerInt} is
   \begin{equation}
   \label{eq:BiggerThan291Power}
       \leq \frac{1}{(2-\tau)X^{\tau-1}}\left(\frac{2^{\tau-1}-1}{\tau-1}+\frac{1}{X}\right)\left((\log{X})^{2-\tau}-5.3441\right).
   \end{equation}

    Let us now move on to study \eqref{eq:lambda2tauLarge} in middle ranges, denote $a(c):=(c+1)/1.99$, where $c\in(0,1.985)$, and start with small values of $\tau$. Similarly as in the previous paragraph, for $\tau \in [1.1,2)$ and $(\log{X})^{a(c)}\geq 29$ we can derive an estimate
    \begin{align}
        &\sum_{29X\leq n < X(\log{X})^{a(c)}} \frac{\lambda_X(n)^2}{n^{\tau}} \notag \\
        &\leq \left(\frac{2^{\tau-1}-1}{X^{\tau-1}}+\frac{1}{X^\tau}\right)\left(\int_{29}^{(\log{X})^{a(c)}} \frac{(m-22)^2}{m^\tau} \, dm+\frac{((\log{X})^{a(c)}-22)^2}{(\log{X})^{a(c)\tau}}\right) \notag\\
        &<\left(\frac{2^{\tau-1}-1}{X^{\tau-1}}+\frac{1}{X^\tau}\right)\left(\frac{(\log{X})^{a(c)(3-\tau)}}{3-\tau}-12\right). \label{eq:lambda2tauSmallMid}
    \end{align}

    In the case $\tau \in [2.1,3)$ we consider both the middle ranges and the large values at the same time to optimise the value around $X=3\cdot10^{12}$. By Lemma \ref{lemma:Tx} we have
    \begin{align}
    &\sum_{n\geq 29X} \frac{\lambda_X(n)^2}{n^{\tau}}\leq \frac{4\cdot0.007\tau}{\pi}\int_{29X}^{\infty} \frac{(\log{n})^3}{n^\tau} \, dn \notag\\
    &=\frac{0.028\tau}{\pi (\tau-1) (29 X)^{\tau-1}} \left((\log{(29X)})^3+\frac{3(\log{(29X)})^2}{\tau-1}+\frac{6(\log{(29X)})}{(\tau-1)^2}+\frac{6}{(\tau-1)^3}\right). 
    \nonumber
    \end{align}
    Hence, this case is complete.

    Let us now estimate the other sums up to infinity and combine our estimates. Let us again consider the case \eqref{eq:sumPower1} first. By partial summation, \eqref{eq:2omegan} and Lemma \ref{lemma:2omeganSqrt} we have
    \begin{align}
        &\sum_{n \geq X\log{X}} \frac{|\lambda_X(n)|}{n^\tau} \leq \tau\int_{X\log{X}}^\infty \frac{2\sqrt{6}\pi^{-2.5}\log{t}+\sqrt{2}\cdot0.588\cdot\pi^{-0.5}}{t^\tau} \, dt \notag\\
        & \leq\frac{2\sqrt{6}\pi^{-2.5}\tau}{(\tau-1)X^{\tau-1}}\left((\log{X})^{2-\tau}+\frac{\log\log{X}+1}{(\tau-1)(\log{X})^{\tau-1}}\right)+\frac{0.4692}{(\tau-1)(X\log{X})^{\tau-1}}. \label{eq:largeX1Power}
    \end{align}
    
    If $\log{X}\geq 29$, the estimate \eqref{eq:sumPower1} follows when we combine estimates \eqref{eq:Constants1Power}, \eqref{eq:BiggerThan291Power}, \eqref{eq:largeX1Power} and the inequalities
    \begin{align*}
        &\frac{2\sqrt{6}}{\pi^{2.5}}+\frac{2^{\tau-1}-1}{\tau(2-\tau)}<0.833, \quad \frac{2\sqrt{6}}{\pi^{2.5}}\left(1+\frac{1}{\log\log{X}}\right)<0.364, \quad 3.1223-\frac{5.3441}{2-\tau}<0, \\
        & 1.3039-\frac{5.3441(2^{\tau-1}-1)}{2-\tau}+\frac{(\tau-1)(\log{X})^{2-\tau}}{(2-\tau)X}+\frac{0.4692}{(\log{X})^{\tau-1}} <1.512,
    \end{align*}
    for all $\tau \in[1.05,3/2]$ and $X\geq e^{29}$. If $\log{X}<29$, then we need to combine only estimates \eqref{eq:Constants1Power} and \eqref{eq:largeX1Power} and note that 
    \begin{align*}
        &\frac{1.3039}{\tau(\log{X})^{2-\tau}}+\frac{3.1312(\tau-1)}{\tau X (\log{X})^{2-\tau}}+\frac{2\sqrt{6}}{\pi^{2.5}(\tau-1)\log{X}} <0.833-\frac{2\sqrt{6}}{\pi^{2.5}}, \\
        & \frac{0.4692}{(\log{X})^{\tau-1}}<1.512 \quad\text{and}\quad \frac{2\sqrt{6}}{\pi^{2.5}}<0.364,
    \end{align*}
    for all $\tau \in[1.05,3/2]$ and $X\geq 3\cdot10^{12}$. The estimate \eqref{eq:sumPower1} follows.

    Lastly, we will consider the remaining case in \eqref{eq:lambda2tauLarge}. Let $\varepsilon(X):=c\log\log{X}/\log{X}<0.01$ for all 
    $X\geq 3\cdot10^{12}$.
    Using \eqref{eq:RamZAUpdate} we obtain
    \begin{align}
        \sum_{X\geq X(\log{X})^{\frac{c+1}{2-\varepsilon(X)}}} \frac{\lambda_X(n)^2}{n^{\tau}}&\leq \left(X(\log{X})^{\frac{c+1}{2-\varepsilon(X)}}\right)^{-(\tau-1-\varepsilon(X))}\sum_{X\geq X(\log{X})^{\frac{c+1}{2-\varepsilon(X)}}} \frac{\lambda_X(n)^2}{n^{1+\varepsilon(X)}} \notag\\
        &<\frac{0.5936 e^{0.01\gamma}}{\varepsilon(X)}\left(X(\log{X})^{\frac{c+1}{2-\varepsilon(X)}}\right)^{-(\tau-1-\varepsilon(X))} \notag\\
        &< \frac{0.5936 e^{0.01\gamma}(\log{X})^{\frac{(3-\tau)(c+1)}{1.99}}}{cX^{\tau-1}\log\log{X}}. \label{eq:cSecond}
    \end{align}
    We will choose 
    $c=0.085$
    to minimise the value at $X=3\cdot10^{12}$. 
    
    In the case $\tau \in [1.1,2)$ we will combine the estimates \eqref{eq:smallntauCases}, \eqref{eq:lambda2tauSmallMid} (only if $(\log{X})^{a(c)}\geq 29$) and \eqref{eq:cSecond}
    The claim follows when we recognise that   for all $X\geq 3\cdot 10^{12}$ we have
    \begin{align*}
        & 3.3465-12\cdot(2^{\tau-1}-1)(\tau-1)+\frac{(\tau-1)(\log{X})^{\frac{1.068(3-\tau)}{1.99}}}{X(3-\tau)}<3.261 \quad\text{and}\quad \\
        &\frac{3.3465-3.264}{\tau-1}+\frac{7.1776}{X}<\frac{2^{\tau-1}-1}{3-\tau}(\log{X})^{0.546(3-\tau)}.
    \end{align*}

\end{proof}

\section{Application to zero-density estimates}\label{mikado}

In this section, we apply our results to refine the explicit zero-density
estimate of Kadiri, Lumley, and Ng \cite{Kadiri}. 
We retain the general framework  \cite{Kadiri}, while updating several
of its principal inputs. In particular, we incorporate our improved estimate
for 
$\lambda_X(n)
=
\sum_{\substack{d\mid n\\ d\leq X}}\mu(d),
$
together with more recent explicit estimates for $\zeta(s)$
and associated arithmetic sums. We propagate these refinements
through the mollified second-moment argument and recompute the resulting
 constants. This leads to the following refined zero-density
estimate.

\begin{theorem}\label{thm:final_zero_density}
Let $
H_0=3\cdot10^{12},
1002\leq H\leq H_0,
\frac{10^{12}}{H_0}\leq k\leq1,$
and suppose that $T\geq H_0$, $T>H$, and $X=kT$.
Let $\alpha>0$, $d>0$, and $
0<\delta\leq\frac{\log(kH_0)}{100}.$
Furthermore, let
\[
\eta_0=0.2362,\qquad
\eta\in[\eta_0,\tfrac12),\qquad
\mu\in[1+\eta_0,1+\eta].
\]
Assume that $\frac12+\frac{d}{\log H_0}<\sigma\leq1,$
that $\widetilde{\mathcal U}(\alpha,k,H_0)>1$,
and $\widetilde{\mathcal U}(\alpha,k,T)$ in  \eqref{eq:U_definition} is decreasing as a function of $T$. Then
\begin{equation*}\label{updatedzero_density}
N(\sigma,T)
\leq
\frac{(T-H)\log T}{2\pi d}
\log\left(
1+
\frac{
\mathcal K_1\log(kT)
T^{\frac{109}{41}(1-\sigma)}
}{
T-H
}
\right)
+
\frac{\mathcal K_2}{2\pi d}(\log T)^2.
\end{equation*}
Consequently,
\begin{equation*}\label{KLNtypeero_density}
N(\sigma,T)
\leq
\frac{\mathcal K_1}{2\pi d}
\log(kT)\log T\,
T^{\frac{109}{41}(1-\sigma)}
+
\frac{\mathcal K_2}{2\pi d}(\log T)^2.
\end{equation*}
In particular, since $k\leq1$, we have
\begin{equation*}\label{compactzero_density}
N(\sigma,T)
\leq
\mathcal K_3
T^{\frac{109}{41}(1-\sigma)}
\log(kT)\log T,
\end{equation*}
where
\begin{equation} \label{K3}
\mathcal K_3
=\frac{\mathcal K_1}{2\pi d}
+
\frac{\mathcal K_2}{2\pi d}
\frac{\log H_0}
{H_0^{\frac{109}{41}(1-\sigma)}
\log(kH_0)}.
\end{equation}
\end{theorem}

The constants $\mathcal{K}_{1}$ and $\mathcal{K}_{2}$ are  defined in \eqref{eq:C1_uniform} and \eqref{C2}, respectively. Some values of these constants are given in Table \ref{tab:refined-ZDE}.
\begin{remark}
Compared with the corresponding zero-density estimate in \cite{Kadiri}, the bound in
Theorem~\ref{thm:final_zero_density} yields improvements in both the
power of $T$ and the logarithmic factor. More precisely, the bound in \cite{Kadiri}
has the form
\[
N(\sigma,T)
\ll
T^{\frac{8}{3}(1-\sigma)}
(\log T)^{5-2\sigma},
\]
whereas our
refinement gives
\[
N(\sigma,T)
\ll
T^{\frac{109}{41}(1-\sigma)}
(\log T)^2.
\]
Since $
\frac{109}{41}=2.6586
<
\frac{8}{3}=2.6667,$
the exponent of $T$ is slightly reduced. 
\end{remark}

    The above zero-density estimate provides the strongest bound for larger values of $T$. For smaller heights, however, we obtain an improved zero-density estimate below.

\begin{theorem}\label{thm:zero_density_lowerheight}
Assume that $\alpha>0$, $d>0$, and $
0<\delta\leq\frac{\log(kH_0)}{100}$, and let $
\eta_0=0.23622\ldots,
\eta\in[\eta_0,\tfrac12),
\mu\in[1+\eta_0,1+\eta].$
Let $
H_0=3\cdot10^{12}, 1002\leq H\leq H_0,
\frac{10^{12}}{H_0}\leq k\leq1,$
and suppose that $T\geq H_0$ and $X=kT$. Assume $T>H$. Assume further that $
\sigma>\frac12+\frac{d}{\log H_0}$ and $\sigma \leq 1$. Then
\begin{equation*}\label{zero_density}
N(\sigma,T)
\leq
\frac{(T-H)\log T}{2\pi d}
\log\left(
1+
\frac{
\mathcal{L}_{1}\log(kT) (\log T)^{ 4(1-\sigma)}
T^{\frac{8}{3}(1-\sigma)}
}{
T-H}
\right)+
\frac{\mathcal{L}_{2}}{2\pi d}(\log T)^2.
\end{equation*}
Consequently,
\begin{equation}\label{KLNzero_density}
N(\sigma,T)
\leq
\frac{\mathcal{L}_{1}}{2\pi d}
\log(kT) (\log T)^{5-4 \sigma}\,
T^{\frac{8}{3}(1-\sigma)}
+
\frac{\mathcal{L}_{2}}{2\pi d}(\log T)^2.
\end{equation}
In particular, we have
\begin{equation}\label{compactKLNzero_density}
N(\sigma,T)
\leq \mathcal{L}_{3}
T^{\frac{8}{3}(1-\sigma)} \log(kT) (\log T)^{5-4\sigma},
\end{equation}
where $\mathcal{L}_{1}, \mathcal{L}_{2}$ and $\mathcal{L}_{3}$ are defined in \eqref{twig}, \eqref{stick}, and  \eqref{L3}.
\end{theorem}
The proof of the above theorem follows the general framework employed in \cite{Kadiri}. In addition to our improved estimate for the truncated
M\"obius divisor sum, we use the following more recent explicit estimates.

\begin{lemma}\cite[Lemma~3.2]{Kadiri}\label{Habiba}
We have
\begin{equation}\label{KLN zeta-pointwise}
\left|\zeta\left(\frac12+it\right)\right|
\le a_1 t^{1/6}\log t, \qquad t\ge 3,
\end{equation}
and
\begin{equation*}\label{zeta-max}
\max_{|t|\le T}\left|\zeta\left(\frac12+it\right)\right|
\le a_1 T^{1/6}\log T+a_2, \qquad T>0,
\end{equation*}
where $
a_1=0.63 $ and $ a_2=2.851.$
\end{lemma}
The preceding lemma provides an explicit Weyl-type bound on the critical line. For our application, we also use the following alternative estimate, which has a smaller power of $t$ and no logarithmic factor, although its leading constant is larger.
\begin{lemma}\label{Andrew}
For $t\geq 3$, we have

\begin{align*}
\left|\zeta\!\left(\frac12+it\right)\right|
    \le 66.7 t^{27/164}, \qquad \text{for all} \ \ t \geq 3
\end{align*}
and
\begin{align} \label{zetaat12}
\max_{|t|\le T}
\left|\zeta \left(\frac12+it\right)\right|
\le
\widetilde{a}_{1} T^{27/164}+\widetilde{a}_{2}, 
\qquad \text{for all} \ \   T>0,
\end{align}
where $\widetilde{a}_{1}=66.7$ and $\widetilde{a}_2
=1.4604$.
\end{lemma}

\begin{proof}
The first statement follows from \cite{PatelYang}. For $T\in[0,3]$, we have
\[
\max_{|t|\le T}
\left|\zeta\!\left(\frac12+it\right)\right|
\le
\max_{|t|\le3}
\left|\zeta\!\left(\frac12+it\right)\right|
=
\left|\zeta\!\left(\frac12\right)\right|
=1.4604=:\widetilde{a}_2,
\]
and combining these completes the proof.
\end{proof}

\subsection{Summary of the method}

The argument in \cite{Kadiri} is based primarily on Ingham's smoothing method combined with Littlewood's classical approach for counting zeroes. Let $
M_X(s)=\sum_{n\leq X}\frac{\mu(n)}{n^s}$ be the truncated M\"{o}bius mollifier, and set $f_X(s)=\zeta(s)M_X(s)-1,$
so that
\[
f_X(s)=\sum_{n>X}\frac{\lambda_X(n)}{n^s}
\qquad \text{and} \qquad
\lambda_X(n)=\sum_{\substack{d\mid n\\ d\leq X}}\mu(d).
\]

Following Littlewood's lemma, the zeroes of $\zeta(s)$ are related to integrals involving $
h_X(s)=1-f_X(s)^2,$ and 
applying this lemma to a rectangle with vertices
$\sigma'+iH$, $\mu+iH$, $\mu+iT$, and $\sigma'+iT$, where
$\frac12<\sigma'<\sigma$ and $\mu>1$, gives
\[ \label{Littlewoodlemma}
\begin{aligned} 
N(\sigma,T)-N(\sigma,H) &
\leq
\frac{1}{2\pi(\sigma-\sigma')}
\bigg(
\int_H^T\log |h_{X}(\sigma'+it)|\text{d}t
\\
&+\int_{\sigma'}^\mu
\arg h_{X}(\tau+iT)\text{d}\tau
-\int_{\sigma'}^\mu
\arg h_{X}(\tau+iH)\text{d}\tau
-\int_H^T\log |h_{X}(\mu+it)|\text{d}t
\bigg),
\end{aligned}
\]
with the main contribution arising from $
\int_H^T \log |h_X(\sigma'+it)|\,dt.$
By Jensen's inequality, this is reduced to estimating the second mollified moment $
F_X(\sigma,T)=\int_0^T |f_X(\sigma+it)|^2\,dt.$
Ingham's smoothing method replaces this sharp moment by the weighted moment 
\begin{equation}\label{ludwig}
M_{g,T}(X,\sigma)
=
\int_{-\infty}^{\infty}
|g(\sigma+it)|^2|f_X(\sigma+it)|^2\,dt,
\end{equation}
where $g$ is chosen to have suitable decay and lower bounds on $[H,T]$. In particular, we use
\[
g(s)=g_T(s)=\frac{s-1}{s}
\exp\left(\alpha\left(\frac{s}{T}\right)^2\right).
\]
Let $\alpha>0, \beta=2$, and suppose there exist positive functions $\omega_1$ and $\omega_2$ such that, for every $\sigma\in[\sigma_1,\sigma_2]$,
\begin{equation*}\label{eq:g_upper}
|g(\sigma+it)|
\le
\omega_1(\sigma,T,\alpha)
e^{-\alpha\left(\frac{|t|}{T}\right)^\beta},
\qquad t\in\mathbb{R},
\end{equation*}
and
\begin{equation}\label{eq:g_lower}
\omega_2(\sigma,T,\alpha)
\le
|g(\sigma+it)|,
\qquad t\in[H,T].
\end{equation}
Here
\begin{align}
\omega_1(\sigma,T,\alpha)
&= e^{\alpha\left(\frac{\sigma}{T}\right)^2} \qquad \text{and} \qquad 
\omega_2(\sigma,T,\alpha)
= \left(1-\frac{1}{H}\right)
e^{\alpha\left(\frac{\sigma}{T}\right)^2-\alpha}.\nonumber
\end{align}
The resulting estimates for $M_{g,T}(X,\sigma)$ yield explicit bounds for $F_X(\sigma,T)$ and hence for the zero-counting function. 
We now turn to estimating the integrals appearing in \eqref{Littlewoodlemma}.

\subsubsection{Explicit bounds for $
\int_H^T \log |h_X(\sigma+it)|\,dt.$}
The following is an explicit version of a well-known mean-value theorem for Dirichlet polynomials. The original method is due to Montgomery and Vaughan; the explicit version is due to Ramar\'{e} \cite{Ram2016}. The best-known published bound for the constant $m_{0}$ comes from the work of Preissmann \cite{Price}, who had $m_0
=
\sqrt{1+\frac{2}{3}\sqrt{\frac{6}{5}}}=1.315\ldots$. We use recent work by Chourasiya and Manna \cite{ShashiRiddhi}, which gives $m_{0} = 1.02174$.
\begin{lemma}\label{lem:montgomery_vaughan}
Let $(u_n)$ be a real-valued sequence and $m_0
= 1.02174$. For  $T\ge 0$, we have
\begin{equation*}\label{eq:mean_value_dirichlet}
\int_0^T
\left|
\sum_{n=1}^{\infty} u_n n^{it}
\right|^2
\,dt
\le
\sum_{n\ge1}
|u_n|^2
\left(T+\pi m_0(n+1)\right).
\end{equation*}
\end{lemma}

We now need some estimates on the number of square-free numbers up to a certain height.
\begin{lemma}\cite[Lemma~3.3]{Kadiri}\label{lem:mobius_sums}
We have
\begin{align}
\sum_{n\leq X}\mu^2(n)
&\leq b_1X
\qquad \text{for all } X\geq1700,
\nonumber
\\
\sum_{n\leq X}\frac{\mu^2(n)}{n}
-\frac{6}{\pi^2}\log X
&\leq b_2
\qquad \text{for all } X\geq1002,
\nonumber
\end{align}
where $b_{1} = 0.62$ and $b_{2} = 1.048$.
\end{lemma}
Armed with Lemmas \ref{lem:montgomery_vaughan} and \ref{lem:mobius_sums} we are able to prove an explicit mean-value estimate for our weighted mollifier in (\ref{ludwig}).

\begin{lemma}\label{lem:mean_square_MX}
Let $T>0$, $X\ge kH_0$, and let $k$ be a constant. Then
\begin{equation*}\label{eq:MX_mean_square}
\int_0^T \left|M_X\!\left(\frac12+it\right)\right|^2 \,dt
\le
\left(\widetilde{C}_1T+\widetilde{C}_2X\right)\log X,
\end{equation*}
where 
\begin{align}
\widetilde{C}_1=\widetilde{C}_1(k)
&=\frac{6}{\pi^2}+\frac{b_2}{\log(kH_0)},
\nonumber
\\
\widetilde{C}_2=\widetilde{C}_2(k)
&=\frac{\pi m_0b_1}{\log(kH_0)}
+\frac{6m_0}{\pi kH_0}
+\frac{\pi m_0b_2}{kH_0\log(kH_0)}.
\nonumber
\end{align}
\begin{proof}
The proof follows that of \cite[Lemma~4.1]{Kadiri},
with the arithmetic estimates therein replaced by
those in Lemma~\ref{lem:mobius_sums}. Applying
Lemma~\ref{lem:montgomery_vaughan} with
$u_n=\mu(n)n^{-1/2}$ with $u_{n}=0$ for $n>X$ and using $X\geq kH_0$
yields the desired estimate.
\end{proof}
\end{lemma}
\begin{lemma}\label{lem:FX_bound}
Let $T>0$ and $X\geq kH_0$. Then
\begin{equation}\label{eq:FX_bound}
F_X\!\left(\frac12,T\right)
\leq
\widetilde{C}_4
\left(
T^{27/164}+\frac{\widetilde{a_2}}{\widetilde{a_1}}
\right)^2
\left(
T+\frac{\widetilde{C}_2}{\widetilde{C}_1}X
\right)
\log X,
\end{equation}
where
\begin{align*}
\widetilde{C}_4 & =\widetilde{C}_4(k)
=
\widetilde{C}_1 \widetilde{a_1}^2
\left(
1+\frac{1}{\sqrt{\widetilde{C}_3}}
\right)^2, \\ \widetilde{C}_3 & 
=\left(
\widetilde a_2^2\widetilde C_1+
(1+2p)(\widetilde a_1^2\widetilde C_1)^{\frac{82}{109}}
\left(\frac{\widetilde a_2^2\widetilde C_2kH_0}{2p}\right)^{\frac{27}{109}}
\right)\log(kH_0).
\end{align*}
\end{lemma}
\begin{proof}
The proof follows the argument of
\cite[Lemma~4.2]{Kadiri}, combined with
Lemma~\ref{lem:mean_square_MX} and the improved
subconvexity estimate \eqref{zetaat12}. Put
$p=27/164$ and
\[
I_0=
\left(\widetilde a_1T^p+\widetilde a_2\right)^2
\left(\widetilde C_1T+\widetilde C_2X\right)\log X.
\]
By the Cauchy-Schwarz inequality, we have
\[
\left| F_X\left(\frac12,T\right) \right|
\leq I_0+2\sqrt{TI_0}+T
=I_0\left(1+\sqrt{\frac{T}{I_0}}\right)^2.
\]
Since $X\geq kH_0$, we obtain
\begin{align*}
\frac{I_0}{T}
&=
\left(\widetilde a_1T^p+\widetilde a_2\right)^2
\left(\widetilde C_1+\frac{\widetilde C_2X}{T}\right)
\log X \geq
\left(
\widetilde a_2^2\widetilde C_1
+\widetilde a_1^2\widetilde C_1 T^{2p}+\frac{\widetilde a_2^2\widetilde C_2kH_0}{T}
\right)\log(kH_0).
\end{align*}
where $
A=\widetilde a_1^2\widetilde C_1 $ and $B=\widetilde a_2^2\widetilde C_2kH_0.$
Since $\widetilde a_1^2\widetilde C_1 T^{2p}+(\widetilde a_2^2\widetilde C_2kH_0)/T$ attains its global minimum at
$T=((\widetilde a_2^2\widetilde C_2kH_0 )/(2p \widetilde a_1^2\widetilde C_1 ))^{1/(1+2p)}$, we have
\[
\widetilde a_1^2\widetilde C_1  T^{2p}+\frac{\widetilde a_2^2\widetilde C_2kH_0}{T}
\geq
(1+2p)(\widetilde a_1^2\widetilde C_1)^{\frac{1}{1+2p}}
\left(\frac{\widetilde a_2^2\widetilde C_2kH_0}{2p}\right)^{\frac{2p}{1+2p}}.
\]
Consequently, $
\frac{I_0}{T}\geq\widetilde C_3,$
where
\[
\widetilde C_3=
\left(
\widetilde a_2^2\widetilde C_1+
(1+2p)(\widetilde a_1^2\widetilde C_1)^{\frac{1}{1+2p}}
\left(\frac{\widetilde a_2^2\widetilde C_2kH_0}{2p}\right)^{\frac{2p}{1+2p}}
\right)\log(kH_0).
\]
It follows that
\[
\left|F_X\left(\frac12,T\right) \right|
\leq I_0
\left(1+\frac{1}{\sqrt{\widetilde C_3}}\right)^2,
\]
which yields \eqref{eq:FX_bound}.
\end{proof}
\begin{lemma}\label{lem:FX_sigma2}
Let $T>0$, $X\ge kH_0$, and let $\frac{10^{12}}{H_{0}} \leq k \leq 1$, $0<\delta \leq \frac{\log (kH_{0})}{100}$, and $\sigma_2=1 +\frac{\delta}{\log X}$. Then
\begin{equation*}\label{eq:FX_sigma2}
F_X(\sigma_2,T)
\le
\left(
 \pi m_{0} \widetilde{C}_5(k,\delta)
+
\frac{\widetilde{C}_6(k,\delta)(T+\pi m_0)}{X \sqrt{\log X}}
\right)
\log X,
\end{equation*}
with $\widetilde{C}_5(k,\delta)=\frac{0.6323e^{\frac{\gamma \delta}{\log{kH_{0}}}}}{\delta}$ and $\widetilde{C}_6(k,\delta)=\frac{1}{e^{2 \delta}}\left(\frac{0.6323e^{\delta(\frac{\gamma}{\log{(k H_{0})}}+1)}}{\delta}+1\right)$, for $X\ge kH_0$.
\end{lemma}

\begin{proof}

Since $
2\sigma_2-1=1+\frac{2\delta}{\log X}$ and $
2\sigma_2=2+\frac{2\delta}{\log X},$ we apply the arithmetic sum estimates from Lemma \ref{lemma:sumlambdaXlog}, following the same approach as in the corresponding theorem of \cite{Kadiri}.

\end{proof}

In~\cite[Theorem~7]{HardyInghPolya}, Hardy, Ingham and P\'{o}lya proved the following convexity estimate.

\begin{lemma}\label{lem:convexity_mollifier}
Let $
\frac12\le \sigma_1<1<\sigma_2,$ let $T>0$, and let $X>1$. Then
\begin{equation*}\label{eq:convexity_mollifier}
M_{g,T}(X,\sigma)
\le
M_{g,T}(X,\sigma_1)^{\frac{\sigma_2-\sigma}{\sigma_2-\sigma_1}}
M_{g,T}(X,\sigma_2)^{\frac{\sigma-\sigma_1}{\sigma_2-\sigma_1}}.
\end{equation*}
\end{lemma}

To obtain a bound for the mollifier $
M_{g,T}(X,\sigma), $ inside the strip $
\frac12\le \sigma\le
1+\frac{\delta}{\log X},$ we require explicit bounds at the endpoints $
\sigma=\frac{1}{2} $ and  $\sigma=1+\frac{\delta}{\log X}.$

\begin{lemma}\label{lem:Mg_bound}
Let $T>0$, $X>0$, $\sigma\ge\frac12$, and let $g$ be the weight function. Then
\begin{equation}\label{eq:Mg_bound}
M_{g,T}(X,\sigma)
\le
4\omega_1(\sigma,T,\alpha)^2
\alpha \beta
\int_0^\infty
x^{\beta-1}
e^{-2\alpha x^\beta}
F_X(\sigma,xT)\,dx.
\end{equation}
\end{lemma}

\begin{proof}
 See the proof of \cite[Lemma~4.5]{Kadiri}.
\end{proof}

In order to evaluate $M_{g,T}$ at $\sigma_{1}=\frac{1}{2}$ and at $\sigma_{2}=1 +\frac{\delta}{\log X}$ we need the following integral 
\begin{equation*}\label{eq:I_definition}
I(A,n) =\int_0^\infty
x^{A}e^{-2\alpha x^\beta}(\log x)^n \text{d}x,
\end{equation*}
where $\alpha,\beta,A>0$ and $n$ is a non-negative integer.

\begin{lemma}\label{lem:Mg_half}
Let $\alpha,\beta>0$, and let $g$ be a function satisfying \eqref{eq:g_lower}. Let $T\geq H_0$, $X=kT$, and
$\frac{10^{12}}{H_0}\leq k\leq1$. Then
\begin{equation*}\label{eq:Mg_half}
M_{g,T}\!\left(X,\frac12\right)
\le
\widetilde{\mathcal{U}}(\alpha,k,T)(\log(kT)) T^{\frac{109}{82}}.
\end{equation*}
\end{lemma}

\begin{proof}
We combine the bound \eqref{eq:Mg_bound} for $M_{g,T}$ with the bound
\eqref{eq:FX_bound} for $F_X\!\left(\frac12,xT\right)$ to obtain
\[
\begin{aligned}
M_{g,T} & \!\left(X,\frac12\right)
\le\;
4\alpha \beta
\widetilde{C}_4
\omega_1\!\left(\frac12,T,\alpha\right)^2
(\log X)
\Bigg\{
T^{109/82}
\int_0^\infty
x^{\beta+\frac{27}{82}}
e^{-2\alpha x^\beta}\,dx
\\
&+\frac{2\widetilde{a}_2}{\widetilde{a}_1}
T^{191/164}
\int_0^\infty
x^{\beta+\frac{27}{164}}
e^{-2\alpha x^\beta}\,dx
+\frac{\widetilde{a}_2^2}{\widetilde{a}_1^2}
T
\int_0^\infty
x^\beta
e^{-2\alpha x^\beta}\,dx
\\
&
+\frac{\widetilde{C}_2}{\widetilde{C}_1}
XT^{27/82}
\int_0^\infty
x^{\beta-\frac{55}{82}}
e^{-2\alpha x^\beta}\,dx
+\frac{2\widetilde{a}_2}{\widetilde{a}_1}
\frac{\widetilde{
C}_2}{\widetilde{C}_1}
XT^{27/164}
\int_0^\infty
x^{\beta-\frac{137}{164}}
e^{-2\alpha x^\beta}\,dx
\\
&
+\frac{\widetilde{a}_2^2}{\widetilde{a}_1^2}
\frac{\widetilde{C}_2}{\widetilde{C}_1}
X
\int_0^\infty
x^{\beta-1}
e^{-2\alpha x^\beta}\,dx
\Bigg\}.
\end{aligned}
\]
Setting $X=kT$ and factoring out the common factor $T^{109/82}\log(kT)$, we obtain
\[
\begin{aligned}
M_{g,T}\!\left(X,\frac12\right)
\le\;&
4\alpha \beta
\widetilde{C}_4
\omega_1\!\left(\frac12,T,\alpha\right)^2 \widetilde{J}(k,T)
(\log(kT))
T^{1+\frac{54}{164}}
,
\end{aligned}
\]
with  
\begin{equation}\label{eq:U_definition}
\widetilde{\mathcal{U}}(\alpha,k,T)
=
4\alpha \beta
\widetilde{C}_4
\omega_1\!\left(\frac12,T,\alpha\right)^2
\widetilde{J}(k,T),
\end{equation}
where 
\begin{align}\label{eq:J_tilde}
\widetilde{J}(k,T)
={}&
I\!\left(\beta+\frac{27}{82},0\right)
+
\frac{k \widetilde{C}_2}{\widetilde{C}_1}
I\!\left(\beta-\frac{55}{82},0\right)
\nonumber\\
&+
\frac{2\widetilde{a}_2}{\widetilde{a}_1T^{27/164}}
\left(
I\!\left(\beta+\frac{27}{164},0\right)
+
\frac{k\widetilde{C}_2}{\widetilde{C}_1}
I\!\left(\beta-\frac{137}{164},0\right)
\right)
\nonumber\\
&+
\frac{\widetilde{a}_2^2}{\widetilde{a}_1^2T^{27/82}}
\left(
I(\beta,0)
+
\frac{k\widetilde{C}_2}{\widetilde{C}_1}I(\beta-1,0)
\right).\nonumber
\end{align}

\end{proof}

\begin{remark}
The improved subconvexity bound yields two savings over the corresponding estimate in  \cite{Kadiri}. First, the power of $T$ decreases. Second, the absence of any $\log t$ factor in the new bound removes the factor $(\log T)^2$ after squaring. Consequently,
$M_{g,T}\!\left(X,\frac12\right)
\ll \log(kT)\,T^{109/82}$
and the auxiliary function $\widetilde{J}(k,T)$ are also simplified, since the terms involving $I(A,1)$ and $I(A,2)$ no longer occur.
\end{remark}

\begin{lemma}\label{lem:Mg_sigma2}
 Let $T\ge H_0$,
$X=kT$, and let $ 1 \geq k \geq \frac{10^{12}}{H_{0}}$, $0< \delta \leq \log (k H_{0})/100$, and $\sigma_2=1+ \frac{\delta}{\log X}$ . Then
\begin{equation*}\label{eq:Mg_sigma2}
M_{g,T}(X,\sigma_2)
\le
\widetilde{\mathcal{V}}(\alpha,k,\delta,T)\log(kT),
\end{equation*}
where
\begin{align}
& \widetilde{\mathcal{V}}(\alpha,k,\delta,T)
=8\alpha
\omega_1(\sigma_2,T,\alpha)^2 \widetilde{K}(k,\delta,T),\nonumber
\\
& \widetilde{K}(k,\delta,T) = \pi m_{0} \widetilde{C}_5(k,\delta)I(1,0)+
\frac{\widetilde{C}_6(k,\delta)}
{k\sqrt{\log(kT)}}
\left(
I(2,0)
+
\frac{\pi m_0}{T}I(1,0)
\right).\nonumber
\end{align}
\end{lemma}

\begin{proof}
Combining the estimate \eqref{eq:Mg_bound} for $M_{g,T}$ with
Lemma~\ref{lem:FX_sigma2}, we obtain
\begin{align}
M_{g,T}(X,\sigma_2)
\leq\;&
4\alpha\beta\,
\omega_1(\sigma_2,T,\alpha)^2
\int_0^\infty
x^{\beta-1}e^{-2\alpha x^\beta}
\left( \pi m_{0}
\widetilde{C}_5(k,\delta)
+
\frac{\widetilde{C}_6(k,\delta)(xT+\pi m_0)}
{X\sqrt{\log X}}
\right)
\log X\,dx.
\nonumber
\end{align}

Setting $X=kT$ and using $\beta=2$ for our choice of weight $g$, we obtain
\[
\begin{aligned}
M_{g,T}(X,\sigma_2)
\leq\;&
8\alpha\,
\omega_1(\sigma_2,T,\alpha)^2
\log(kT)
\\
&\times
\left\{ \pi m_{0}
\widetilde{C}_5(k,\delta)I(1,0)
+
\frac{\widetilde{C}_6(k,\delta)}
{k\sqrt{\log(kT)}}
\left(
I(2,0)
+
\frac{\pi m_0}{T}I(1,0)
\right)
\right\}.
\end{aligned}
\]

Define
\begin{equation*}\label{eq:K_definition}
\begin{aligned}
\widetilde{K}(k,\delta,T)
={}&
\pi m_{0} \widetilde{C}_5(k,\delta)I(1,0)+
\frac{\widetilde{C}_6(k,\delta)}
{k\sqrt{\log(kT)}}
\left(
I(2,0)
+
\frac{\pi m_0}{T}I(1,0)
\right).
\end{aligned}
\end{equation*}
Hence
\[
M_{g,T}(X,\sigma_2)
\leq
8\alpha\,
\omega_1(\sigma_2,T,\alpha)^2
\widetilde{K}(k,\delta,T)\log(kT),
\]
and thus we conclude the lemma.
\end{proof}
The above refinement improves the logarithmic factor in the second term of the bound, replacing the factor $\log X$ by $\sqrt{\log X}$, while leaving the  structure of the estimate unchanged.

Finally, we provide bounds for $M_{g,T}.$
\begin{lemma}\label{lem:Mg_general_improved}
Let $T\geq H_0$ and $X=kT$. Assume that $
\frac12\leq \sigma\leq 1+\frac{\delta}{\log X}.$
Then
\begin{equation*}\label{eq:Mg_general_improved}
\begin{aligned}
M_{g,T}(X,\sigma)
\leq\;&
e^{
\frac{109}{41}\delta(2\sigma-1)M(k,\delta)
}
\widetilde{\mathcal{U}}(\alpha,k,T)^{
2(1-\sigma)+
\frac{2\delta(2\sigma-1)}
{\log(kT)+2\delta}
}\\
& \times
\widetilde{\mathcal{V}}(\alpha,k,\delta,T)^{
2\sigma-1-
\frac{2\delta(2\sigma-1)}
{\log(kT)+2\delta}
}
\log(kT)\,
T^{\frac{109}{41}(1-\sigma)},
\end{aligned}
\end{equation*}
where
\[
M(k,\delta)
=
\max\left\{
\frac{\log H_0}{\log(kH_0)+2\delta},
1
\right\}.
\]
\end{lemma}

\begin{proof}
Let $
\sigma_1=\frac12$ and
$\sigma_2=1+\frac{\delta}{\log X},$
and let $\sigma\in[\sigma_1,\sigma_2]$. By  Lemma~\ref{lem:convexity_mollifier} we have
$
M_{g,T}(X,\sigma)
\leq
M_{g,T}(X,\sigma_1)^a
M_{g,T}(X,\sigma_2)^b,
$,
where
\[
a=
\frac{\sigma_2-\sigma}{\sigma_2-\sigma_1},
\qquad
b=\frac{\sigma-\sigma_1}{\sigma_2-\sigma_1}
\qquad \text{with} \qquad
a+b=1.
\]
Applying Lemmas~\ref{lem:Mg_half} and \ref{lem:Mg_sigma2}, we obtain
\[
\begin{aligned}
M_{g,T}(X,\sigma)
\leq\;&
\widetilde{\mathcal{U}}(\alpha,k,T)^a
\widetilde{\mathcal{V}}(\alpha,k,\delta,T)^b
(\log(kT))^{a+b}
T^{\frac{109}{82}a}
\\
=\;&
\widetilde{\mathcal{U}}(\alpha,k,T)^a
\widetilde{\mathcal{V}}(\alpha,k,\delta,T)^b
\log(kT)
T^{\frac{109}{82}a}.
\end{aligned}
\]
Since $X=kT$, we have
\[
a
=
2(1-\sigma)
+
\frac{2\delta(2\sigma-1)}
{\log(kT)+2\delta} \qquad \text{and} \qquad b
=
2\sigma-1
-
\frac{2\delta(2\sigma-1)}
{\log(kT)+2\delta}.
\]
Therefore, $
\frac{109}{82}a
=
\frac{109}{41}(1-\sigma)
+
\frac{109\delta(2\sigma-1)}
{41(\log(kT)+2\delta)}.$
Hence
\[
T^{\frac{109}{82}a}
=
T^{\frac{109}{41}(1-\sigma)}
\exp\left(
\frac{109\delta(2\sigma-1)\log T}
{41(\log(kT)+2\delta)}
\right).
\]
Using
\[
\frac{\log T}{\log(kT)+2\delta}
\leq
M(k,\delta)
=
\max\left\{
\frac{\log H_0}{\log(kH_0)+2\delta},
1
\right\},
\]
we obtain
$
T^{\frac{109}{82}a}
\leq
e^{
\frac{109}{41}\delta(2\sigma-1)M(k,\delta)
}
T^{\frac{109}{41}(1-\sigma)}.
$
Substituting this estimate, together with the expressions for $a$ and
$b$, into the preceding convexity bound yields the desired result.
\end{proof}

\begin{lemma}\label{lem:FX_difference_improved}
Let $
\sigma\in\left[\frac12,1\right],$ for $
\alpha>0.$ Suppose that $T\geq H_0\geq H>0$ and $X=kT$. Assume also that $
0<\delta \leq 
\frac{\log(k H_0)}{100}.$
Then
\begin{equation*}\label{eq:FX_difference_improved}
\begin{aligned}
F_X(\sigma,T)-F_X(\sigma,H)
\leq\;&
\frac{
e^{
\frac{109}{41}\delta(2\sigma-1)M(k,\delta)
}
}{
2\omega_2(\sigma,T,\alpha)^2
}
\widetilde{\mathcal{U}}(\alpha,k,T)^{
2(1-\sigma)
+
\frac{2\delta(2\sigma-1)}
{\log(kT)+2\delta}
}
\widetilde{\mathcal{V}}(\alpha,k,\delta,T)^{
2\sigma-1-
\frac{2\delta(2\sigma-1)}
{\log(kT)+2\delta}
}
\\
&\times
\log(kT)\,
T^{\frac{109}{41}(1-\sigma)}.
\end{aligned}
\end{equation*}
\end{lemma}

\begin{proof} The proof follows that of \cite[Lemma~4.9]{Kadiri}. The only modification is that we replace the corresponding estimate for $M_{g,T}(X,\sigma)$ used there by the refined bound in our Lemma~\ref{lem:Mg_general_improved}.
\end{proof}

\begin{remark}
The absence of the logarithmic factor from the estimate $\zeta(\frac{1}{2}+it)
\ll t^{27/164}$
yields a corresponding logarithmic saving throughout the interpolation argument. In particular, the factor $(\log T)^2$ occurring at $\sigma=\frac12$ in the \cite{Kadiri} estimate disappears, and hence the interpolated factor
$(\log T)^{4(1-\sigma)}$
is no longer present. Consequently, the estimate for
$F_X(\sigma,T)-F_X(\sigma,H)$ retains only the factor $\log(kT)$ arising from the mollifier mean-square estimate.
\end{remark}

\subsubsection{Explicit upper bounds for $
\int_{\sigma'}^{\mu}\arg h_X(\tau+iT)\,d\tau
-
\int_{\sigma'}^{\mu}\arg h_X(\tau+iH)\,d\tau
$}

Here we adopt the bounds obtained in \cite{Kadiri}, since its contribution to the final zero-density estimate is negligible. The only modification required is at one step, where our improved estimate for the truncated M\"{o}bius divisor sum, $T(X)$, can be incorporated.
\begin{lemma}\label{lem:argument-bound}
Let $H_0=3 \cdot 10^{12}$, $X=kT$ with $k>0$, and suppose $1002\leq H\leq H_0\leq T, X\ge kH_0$, and $X\le T$.
Let $\eta\in[\eta_0,1/2)$, where $\eta_0=0.2362$,
and $1/2\le\sigma'<1<\mu\le1+\eta$.
Assume $H,T$ are not ordinates of zeroes of $h_X$.
Put
\begin{align}
 b_5(\eta)&=\frac{\zeta(1+\eta)^4}{\zeta(2+2\eta)^2}
       +\frac{2\zeta(1+\eta)^2}{\zeta(2+2\eta)},\nonumber
       \\
 \widetilde b_6(X,\eta)&=\frac{1+\eta}{\eta X^\eta}
 \left(0.833(\log X)^{1-\eta}+\frac{1.512}{1+\eta}
 +\frac{0.364\log\log X}{\eta(\log X)^\eta}\right),\label{eq:b6}\\
 b_7(k,\eta,H_0)&=\left(1+\frac{2}{3.006\zeta(1+\eta)(kH_0)^{1+\eta}}\right)
 (3.006\zeta(1+\eta))^2,
 \nonumber
 \\
 b_8(\eta,H)&=\left(\frac{(2+\eta)^2}{H^2}
 +\left(1+\frac{1+2\eta}{H}\right)^2\right)^{1/2}.
 \nonumber
\end{align}
For a uniform estimate, define $m=1-\widetilde{b_{6}}(10^{9},\eta)^2.$
For $\eta \geq \eta_{0}=0.2362$, we have $m>0$. Set
\begin{align}
 \widetilde b_9(k,\eta,H)
 &=\frac{\pi}{\log2}\log b_7(k,\eta,H_0)
 +\frac{\pi}{\log2}\log b_5(\eta)
 -\frac{2\pi}{\log2}\log m_\eta+\pi
 +\frac{2(1+2\eta)}{\log2}\log\left(\frac{b_8(\eta,H)}{2\pi}\right), \nonumber
 \\
 \widetilde C_7(k,\eta,H)
 &=\frac{2(1+2\eta)+2\pi(1+\eta)}{\log2}
 +\frac{\widetilde b_9(k,\eta,H)}{\log H_0}.\nonumber
\end{align}
Then
\begin{equation*}\label{eq:new-argument-integral}
\left|\int_{\sigma'}^\mu\arg h_X(\tau+iT)\,d\tau
-\int_{\sigma'}^\mu\arg h_X(\tau+iH)\,d\tau\right|
\le \widetilde C_7(k,\eta,H)(\mu-\sigma')\log T.
\end{equation*}
\end{lemma}

\begin{proof}
The proof follows the Backlund--Jensen argument of \cite{Kadiri}. The only change
is the bound for $f_X(s)$ on $\Re s=1+\eta$. Since
$\lambda_X(n)=0$ for $n\le X$, our improved arithmetic estimate \eqref{lambdasquareestim},
with $\tau=1+\eta\in[1.05,3/2]$, gives
\[
 |f_X(1+\eta+it)|\le\sum_{n>X}\frac{|\lambda_X(n)|}{n^{1+\eta}}
 <\widetilde b_6(X,\eta).
\]
Hence, recalling $h_X=1-f_X^2$,
\[
 \Re h_X(1+\eta+it)\ge 1-|f_X(1+\eta+it)|^2
 \ge m>0.
\]
The upper bounds on $h_X$ in the right half-plane and on the left
semicircle are unchanged, giving $b_5,b_7,b_8$ above. Substituting
$m$ into the argument in \cite{Kadiri} replaces their $b_9$ by
$\widetilde b_9$. Summing the bounds at heights $H,T$, and using
$H\le T$, $X\le T$, and $H_0\le T$, gives
\[
 |\arg h_X(\tau+iH)|+|\arg h_X(\tau+iT)|
 \le \widetilde C_7(k,\eta,H)\log T.
\]
Integration over $[\sigma',\mu]$ proves the assertion.
\end{proof}

\subsubsection{Explicit lower bounds for $\int_H^T\log |h_X(\mu+it)|\text{d}t $}

First, observe that for $\mu\ge 1+\eta_0=1.23622\ldots,$
we have $|f_X(\mu+it)|<1.$

\begin{lemma}\label{lem:hX_lower}
Assume $\mu\ge 1+\eta_0$, where $\eta_0=0.2362$. Let
$X=kT$, where $T\ge H_0$,
$k\le1$, and $2\pi m_0\le H<T$. Then
\begin{equation*}\label{eq:hX_lower}
-
\int_H^T
\log |h_X(\mu+it)|\,dt
\le
\widetilde{C}_8(k,\mu)\log T,
\end{equation*}
where
\begin{equation*}\label{eq:C8}
\begin{aligned}
\widetilde{C}_8(k,\mu)
:={}&
\frac{b_{10}(k,\mu)}
{(kH_0)^{2\mu-2}\log H_0}
\Bigg[
\left(
\frac{1}{k}
+
\frac{2\pi m_0}{kH_0}
\right)
Q(kH_0,2\mu)
+2\pi m_0\,Q(kH_0,2\mu-1)
\Bigg],
\end{aligned}
\end{equation*}
where
\[
b_{10}(k,\mu)
=\frac{
-\log\!\left(1-\widetilde{b}_6(kH_0,\mu-1)^2\right)
}{
\widetilde{b}_6(kH_0,\mu-1)^2
},
\]
where $\widetilde{b_{6}}$ is defined in \eqref{eq:b6}.
\end{lemma}

\begin{proof}
The proof is identical to that of \cite[Lemma~4.13]{Kadiri} up to
\begin{equation*}\label{eq:logh3}
-
\int_H^T
\log|h_X(\mu+it)|\,dt
\leq
b_{10}(k,\mu)
\int_H^T
|f_X(\mu+it)|^2\,dt.
\end{equation*}
Applying Lemma~\ref{lem:montgomery_vaughan} with (\ref{def:lambda}) and (\ref{eq:2omegan}) gives
\[
\begin{aligned}
\int_H^T |f_X(\mu+it)|^2\,dt
\leq{}&
(T-H+2\pi m_0)
\sum_{n>X}\frac{\lambda_X(n)^2}{n^{2\mu}}
+
2\pi m_0
\sum_{n>X}\frac{\lambda_X(n)^2}{n^{2\mu-1}}.
\end{aligned}
\]
Since $\mu\in[1+\eta_0,\frac32)$, both
$\tau=2\mu$ and $\tau=2\mu-1$ lie in the admissible ranges and hence, by Lemma~\ref{lambdasquareestim}, we have
\[
\begin{aligned}
\int_H^T |f_X(\mu+it)|^2\,dt
\leq{}&
(T-H+2\pi m_0)
\frac{Q(X,2\mu)}{X^{2\mu-1}}
+
2\pi m_0
\frac{Q(X,2\mu-1)}{X^{2\mu-2}},
\end{aligned}
\]
where $Q(X, 2 \mu)$ and $Q(X, 2 \mu -1)$ are defined in \eqref{Qxt}.
Using $X=kT$, $T-H\leq T$, and the monotonicity of $
\frac{Q(kT,\tau)}
{(kT)^{2\mu-2}\log T},$ in $T$ for $ T\geq H_0,$
we deduce that
\[
\begin{aligned}
\int_H^T |f_X(\mu+it)|^2\,dt
\leq{}&
\frac{\log T}
{(kH_0)^{2\mu-2}\log H_0}
\Bigg[
\left(
\frac1k+\frac{2\pi m_0}{kH_0}
\right)
Q(kH_0,2\mu)+2\pi m_0 Q(kH_0,2\mu-1)
\Bigg],
\end{aligned}
\]
and thus it concludes the lemma.
\end{proof}


\subsubsection{Proof of Theorem~\ref{thm:final_zero_density}}

\begin{proof}
By the hypotheses on $\delta$ and $T$, we have $
X=kT\geq kH_0\geq e^{100\delta}.$
Thus, the hypotheses of Lemma~\ref{lemma:sumlambdaXlog} are satisfied.
We first assume that $T$ is not the ordinate of a zero of $\zeta(s)$.
Combining Littlewood's lemma with
Lemmas~\ref{lem:FX_difference_improved},
\ref{lem:argument-bound} and~\ref{lem:hX_lower}, we obtain
\begin{align}
N(\sigma,T)
\leq{}&
\frac{T-H}{2\pi(\sigma-\sigma')}
\log\!\left(
1+\frac{\mathcal A(\sigma',T)\log(kT)
T^{\frac{109}{41}(1-\sigma')}}{T-H}
\right) \nonumber\\
&+\frac{\bigl[\widetilde C_7(k,\eta,H)(\mu-\sigma')
+\widetilde C_8(k,\mu)\bigr]\log T}
{2\pi(\sigma-\sigma')},
\label{zerodensity}
\end{align}
where
\begin{equation}\label{eq:A-sigma-prime}
\begin{aligned}
\mathcal A(\sigma',T)
={}&\frac{\exp\!\left(\frac{109}{41}\delta(2\sigma'-1)
M(k,\delta)\right)}{2\omega_2(\sigma',T,\alpha)^2}
\widetilde{\mathcal U}(\alpha,k,T)^{
2(1-\sigma')+\frac{2\delta(2\sigma'-1)}{\log(kT)+2\delta}}
\widetilde{\mathcal V}(\alpha,k,\delta,T)^{
2\sigma'-1-\frac{2\delta(2\sigma'-1)}{\log(kT)+2\delta}}.
\end{aligned}
\end{equation}

Following \cite{Kadiri}, we choose $
\sigma'=\sigma-\frac{d}{\log T},$ for $ d>0.$
Since $T\geq H_0$, the assumption $\sigma>\frac12+\frac{d}{\log H_0}$
ensures that $\sigma'>\frac12$. Moreover, $
\frac{1}{\sigma-\sigma'}=\frac{\log T}{d}$ and hence
\[
T^{\frac{109}{41}(1-\sigma')}
=e^{\frac{109d}{41}}T^{\frac{109}{41}(1-\sigma)}.
\]
Substituting these identities into~\eqref{zerodensity} gives
\begin{align}
N(\sigma,T)
\leq{}&\frac{(T-H)\log T}{2\pi d}
\log\!\left(
1+\frac{e^{\frac{109d}{41}}\mathcal A(\sigma',T)
\log(kT)T^{\frac{109}{41}(1-\sigma)}}{T-H}
\right)\nonumber\\
&+\frac{\widetilde C_7(k,\eta,H)(\mu-\sigma')
+\widetilde C_8(k,\mu)}{2\pi d}(\log T)^2.
\label{eq:ZDE-after-shift}
\end{align}

We now make the coefficients uniform in $T$. Define
\begin{equation}\label{eq:C1_uniform}
\mathcal K_1
:=e^{\frac{109d}{41}}
\sup_{T\geq H_0}\mathcal A\!\left(\sigma-\frac{d}{\log T},T\right),
\end{equation}
where $\mathcal A$ is given in~\eqref{eq:A-sigma-prime}.
Thus $e^{\frac{109d}{41}}\mathcal A(\sigma',T)\leq \mathcal K_1$
for every $T\geq H_0$. On the other hand,
\[
\mu-\sigma'
=\mu-\sigma+\frac{d}{\log T}
\leq\mu-\sigma+\frac{d}{\log H_0}.
\]
Since $\widetilde C_7(k,\eta,H)\geq0$, we set
\begin{equation}\label{C2}
\mathcal K_2
:=\widetilde C_7(k,\eta,H)
\left(\mu-\sigma+\frac{d}{\log H_0}\right)
+\widetilde C_8(k,\mu).
\end{equation}
Consequently,~\eqref{eq:ZDE-after-shift} yields
\begin{equation*}\label{eq:final-ZDE-logarithmic}
N(\sigma,T)
\leq
\frac{(T-H)\log T}{2\pi d}
\log\!\left(
1+\frac{\mathcal K_1\log(kT)
T^{\frac{109}{41}(1-\sigma)}}{T-H}
\right)
+\frac{\mathcal K_2}{2\pi d}(\log T)^2.
\end{equation*}
Finally, using $\log(1+x)\leq x$ for $x\geq0$, we obtain
\[
N(\sigma,T)
\leq
\frac{\mathcal K_1}{2\pi d}\log(kT)\log T\,
T^{\frac{109}{41}(1-\sigma)}
+\frac{\mathcal K_2}{2\pi d}(\log T)^2,
\]
as claimed. Finally, factoring out the common power of $T$, we obtain the desired result.

The initial assumption that $T$ is not the ordinate of a zero
may be removed by taking a limit through admissible heights,
using the standard convention for $N(\sigma,T)$.
\end{proof}

\subsubsection{Proof of Theorem~\ref{thm:zero_density_lowerheight}}
\label{ZDsmallerheight}

\begin{proof}
The proof follows the framework of \cite{Kadiri}, as in the proof of
Theorem~\ref{thm:final_zero_density}, but uses the classical
subconvexity estimate \eqref{KLN zeta-pointwise} in place of
\eqref{zetaat12}. We retain the critical-line estimates of
\cite[Lemmas~4.1, 4.2 and 4.6]{Kadiri}, together with the
associated constants $C_1,C_2,C_3,C_4$ and $\mathcal U$.
At the right-hand endpoint $\sigma_2=1+\delta/\log X$,
we use Lemmas~\ref{lem:FX_sigma2} and~\ref{lem:Mg_sigma2}.

Using the critical-line estimates  with
Lemma~\ref{lem:Mg_sigma2} and applying the convexity estimate
of Lemma~\ref{lem:convexity_mollifier}, we obtain
\[
M_{g,T}(X,\sigma')
\leq \mathcal U(\alpha,k,T)^a
\widetilde{\mathcal V}(\alpha,k,\delta,T)^b
\log(kT)(\log T)^{2a}T^{4a/3},
\]
where
\[
a=2(1-\sigma')+\frac{2\delta(2\sigma'-1)}{\log(kT)+2\delta},
\qquad b=1-a.
\]
By the definition of $a$, we have
\[
T^{4a/3}
=
T^{\frac83(1-\sigma')}
\exp\left(
\frac{8\delta(2\sigma'-1)\log T}
{3(\log(kT)+2\delta)}
\right).
\]
Moreover,
\[
(\log T)^{2a}=(\log T)^{4(1-\sigma')}
\exp\left(\frac{4\delta(2\sigma'-1)\log\log T}
{\log(kT)+2\delta}\right).
\]
Using the lower bound \eqref{eq:g_lower} for the weight
and the symmetry of the integrand, as in
\cite[Lemma~4.9]{Kadiri}, we therefore obtain
\[
F_X(\sigma',T)-F_X(\sigma',H)
\leq \mathcal A_1(\sigma',T)\log(kT)
(\log T)^{4(1-\sigma')}T^{\frac83(1-\sigma')}
\exp\left(\frac{4\delta(2\sigma'-1)\log\log T}
{\log(kT)+2\delta}\right),
\]
where
\[
\mathcal A_1(\sigma',T)=
\frac{\exp(\frac83\delta(2\sigma'-1)M(k,\delta))}
{2\omega_2(\sigma',T,\alpha)^2}
\mathcal U(\alpha,k,T)^a
\widetilde{\mathcal V}(\alpha,k,\delta,T)^b.
\]

Assume first that the boundary of the Littlewood rectangle
contains no zeroes of $h_X$, with $H<T$ and $N(\sigma,H)=0$.
Combining Littlewood's lemma and Jensen's inequality with the
preceding estimate and Lemmas~\ref{lem:argument-bound}
and~\ref{lem:hX_lower}, and choosing
$\sigma'=\sigma-d/\log T$, we obtain
\begin{align}
N(\sigma,T)\leq{}&
\frac{(T-H)\log T}{2\pi d}
\log\left(1+\frac{e^{8d/3}\mathcal A_1(\sigma',T)
E(\sigma,T)\log(kT)(\log T)^{4(1-\sigma)}
T^{\frac83(1-\sigma)}}{T-H}\right)\nonumber\\
&+\frac{\widetilde C_7(k,\eta,H)(\mu-\sigma')+
\widetilde C_8(k,\mu)}{2\pi d}(\log T)^2, \nonumber
\end{align}
where
\[
E(\sigma,T)=\exp\left(
\frac{4d\log\log T}{\log T}+
\frac{4\delta(2\sigma'-1)\log\log T}{\log(kT)+2\delta}
\right).
\]
Here we have used
$T^{\frac83(1-\sigma')}=e^{8d/3}T^{\frac83(1-\sigma)}$
and $$(\log T)^{4(1-\sigma')}=(\log T)^{4(1-\sigma)}
\exp(4d\log\log T/\log T).$$

Since $T\geq H_0$, we have
$\mu-\sigma'\leq\mu-\sigma+d/\log H_0$.
Define the uniform coefficients
\begin{align}
\mathcal L_1&=e^{8d/3}\sup_{T\geq H_0}
\left\{\mathcal A_1\left(\sigma-\frac d{\log T},T\right)
E(\sigma,T)\right\} \label{twig},\\
\mathcal L_2&=\widetilde C_7(k,\eta,H)
\left(\mu-\sigma+\frac d{\log H_0}\right)
+\widetilde C_8(k,\mu).\label{stick}
\end{align}

These coefficients are finite, since $\mathcal U$
and $\widetilde{\mathcal V}$ are bounded on
$T\geq H_0$ by their explicit expressions.
The remaining exponential factors are also
bounded.
Substitution yields

\[
N(\sigma,T)\leq
\frac{(T-H)\log T}{2\pi d}
\log\left(1+\frac{\mathcal L_1\log(kT)
(\log T)^{4(1-\sigma)}T^{\frac83(1-\sigma)}}{T-H}\right)
+\frac{\mathcal L_2}{2\pi d}(\log T)^2.
\]
Applying $\log(1+x)\leq x$ 
%
establishes~\eqref{KLNzero_density}. Now, taking the factor $T^{\frac{8}{3} (1-\sigma)} \log (kT) (\log T)^{5-4\sigma}$ out of the expression gives
\eqref{compactKLNzero_density}, with
\begin{align}\label{L3}
\mathcal L_3
=\frac{\mathcal L_1}{2\pi d}
+
\frac{\mathcal L_2}{2\pi d}
\frac{(\log H_0)^{4 \sigma -3}}
{H_0^{\frac83(1-\sigma)}\log(kH_0)}.
\end{align}
The case in which $T$ is the ordinate of a zero
follows by the usual limiting argument.

\end{proof}

\begin{remark}
The application of $\log(1+x)\leq x$ in the proofs of
Theorems~\ref{thm:final_zero_density} and
\ref{thm:zero_density_lowerheight} may result in a
considerable loss of numerical sharpness.
Indeed, the arguments of the logarithmic terms,
after subtracting $1$, tend to zero as $T\to\infty$
if and only if $\sigma>68/109$ and $\sigma>5/8$,
respectively.
For numerical applications, particularly when $\sigma$
is close to these thresholds or below them, it is
therefore preferable to retain the original
logarithmic forms of the estimates.
\end{remark}

\subsection{Computations}

In view of the preceding remark, we distinguish between
the original logarithmic zero-density estimates and their
simplified forms obtained using the inequality
$\log(1+x)\leq x$.

In this section, we present numerical values of the
constants in our  zero-density estimates.
In \S\ref{nuovo}, we use Lemma~\ref{Andrew} to bound
$|\zeta(1/2+it)|$, whereas in \S\ref{vecchio}, we use Lemma~\ref{Habiba}.
We subsequently compare the two estimates and determine
the heights beyond which the former provides a stronger
upper bound.
Throughout this section, we take
$
H_0=3\cdot 10^{12}.$
\subsubsection{The estimate using Lemma~\ref{Andrew}}
\label{nuovo}

We first consider the zero-density estimate obtained
using the improved subconvexity bound in
Lemma~\ref{Andrew}. The simplified form of the estimate
is given by
\begin{equation}\label{eq:refined-ZDE-numerical}
N(\sigma,T)
\leq
A_1\log(k_1T)\log T\,
T^{\frac{109}{41}(1-\sigma)}
+
B_1(\log T)^2,
\end{equation}
where $
A_1=\frac{\mathcal K_1}{2\pi d}$ and $
B_1=\frac{\mathcal K_2}{2\pi d}.$
The numerical values of these constants, together with
the corresponding parameter choices, are presented in
Table~\ref{tab:refined-ZDE}.


\begin{table}[ht]
\centering
\caption{Numerical constants for the refined zero-density
estimate in Theorem~\ref{thm:final_zero_density}.}
\label{tab:refined-ZDE}
\renewcommand{\arraystretch}{1.15}
\resizebox{\textwidth}{!}{%
\begin{tabular}{c|rrrrr|rr|r}
\hline
$\sigma_0$ & $k$ & $\mu$ & $\alpha$ & $\delta$ & $d$
& $A_1$ & $B_1$ & $\mathcal K_3$ \\
\hline
0.60  & 0.48059 & 1.251 & 0.27225 & 0.27996 & 0.32376
& 3218.4325 & 5.6463 & 3218.4326 \\
0.65  & 0.62823 & 1.249 & 0.24080 & 0.28264 & 0.32286
& 1880.6324 & 5.2172 & 1880.6325 \\
0.70  & 0.86712 & 1.247 & 0.20806 & 0.28587 & 0.32181
& 1085.6381 & 4.7879 & 1085.6382 \\
0.75  & 1.00000 & 1.245 & 0.17794 & 0.28729 & 0.32097
& 618.6699 & 4.3530 & 618.6700 \\
0.80  & 1.00000 & 1.245 & 0.15024 & 0.28729 & 0.32025
& 349.1364 & 3.9316 & 349.1365 \\
0.85  & 1.00000 & 1.245 & 0.12296 & 0.28729 & 0.31940
& 194.9340 & 3.5097 & 194.9341 \\
0.86  & 1.00000 & 1.245 & 0.11758 & 0.28729 & 0.31921
& 173.2343 & 3.4253 & 173.2344 \\
0.87  & 1.00000 & 1.245 & 0.11222 & 0.28729 & 0.31902
& 153.8687 & 3.3407 & 153.8689 \\
0.875 & 1.00000 & 1.245 & 0.10956 & 0.28729 & 0.31892
& 144.9837 & 3.2985 & 144.9840 \\
\hline
\end{tabular}%
}
\end{table}

Although the leading coefficients $A_1$ in
Table~\ref{tab:refined-ZDE} are relatively large,
the estimate benefits from improvements in both
the exponent of $T$ and the logarithmic factor.

More precisely, the corresponding estimate of
Kadiri, Lumley and Ng~\cite{Kadiri} is of the form
\begin{equation*}\label{eq:KLN-comparison}
N(\sigma,T)
\leq
A_{\mathrm{KLN}}
(\log(k_{\mathrm{KLN}}T))^{2\sigma}
(\log T)^{5-4\sigma}
T^{\frac83(1-\sigma)}
+
B_{\mathrm{KLN}}(\log T)^2.
\end{equation*}

Since $
\frac83-\frac{109}{41}=\frac1{123},$
the estimate in \eqref{eq:refined-ZDE-numerical}
provides a power saving of $(1-\sigma)/123$
in the exponent of $T$.
Consequently, despite the larger leading coefficient,
the estimate obtained using Lemma~\ref{Andrew}
is asymptotically stronger than the corresponding
estimate in \cite{Kadiri}.
\subsubsection{The estimate using Lemma~\ref{Habiba}}
\label{vecchio}

We next consider the zero-density estimate obtained
using the  bound in
Lemma~\ref{Habiba}, together with our improved
arithmetic estimates. By Theorem~\ref{thm:zero_density_lowerheight}, we obtain
\begin{equation}\label{eq:classical-ZDE-numerical}
N(\sigma,T)
\leq
A_2\log(k_2T)(\log T)^{5-4\sigma}
T^{\frac83(1-\sigma)}
+
B_2(\log T)^2,
\end{equation}
where $
A_2=\frac{\mathcal L_1}{2\pi d},$ and $
B_2=\frac{\mathcal L_2}{2\pi d}.$
Unlike the estimate in \S\ref{nuovo}, this estimate
retains the exponent of $T$ appearing in
\cite{Kadiri}. Our improved arithmetic
estimates do yield a saving in the logarithmic factor,
and lead to smaller leading
coefficients than those in Table~\ref{tab:refined-ZDE}.

The parameters $k,\mu,\alpha,\delta$ and $d$ are chosen
to obtain small values of the leading coefficient $A_2$,
subject to the hypotheses of
Theorem~\ref{thm:zero_density_lowerheight}.
The numerical values of $\mathcal L_1$, $\mathcal L_2$,
$A_2$, $B_2$ and $\mathcal L_3$, together with the
corresponding parameter choices, are presented in
Table~\ref{smallerheight-KLN}.
\begin{table}[ht]
\centering
\caption{Numerical constants for the zero-density estimate
in Theorem~\ref{thm:zero_density_lowerheight}}
\label{smallerheight-KLN}
\renewcommand{\arraystretch}{1.15}
\resizebox{\textwidth}{!}{%
\begin{tabular}{c|rrrrr|rr|rr|r}
\hline
$\sigma_0$ & $k$ & $\mu$ & $\alpha$ & $\delta$ & $d$
& $\mathcal L_1$ & $\mathcal L_2$
& $A_{2}$ & $B_{2}$ & $\mathcal L_3$ \\
\hline
0.60 & 0.53322 & 1.251 & 0.27770 & 0.28100 & 0.31906
& 3.8796 & 11.4831 & 1.9353 & 5.7281 & 1.9353 \\
0.65 & 0.68910 & 1.249 & 0.24379 & 0.28357 & 0.31906
& 5.7459 & 10.5812 & 2.8662 & 5.2782 & 2.8662 \\
0.70 & 0.94993 & 1.247 & 0.20859 & 0.28678 & 0.31906
& 8.3939 & 9.6794 & 4.1871 & 4.8283 & 4.1871 \\
0.75 & 1.00000 & 1.245 & 0.17752 & 0.28729 & 0.31906
& 12.1023 & 8.7775 & 6.0370 & 4.3785 & 6.0370 \\
0.80 & 1.00000 & 1.245 & 0.14756 & 0.28729 & 0.31906
& 17.2611 & 7.9104 & 8.6103 & 3.9459 & 8.6103 \\
0.85 & 1.00000 & 1.245 & 0.11812 & 0.28729 & 0.31906
& 24.3073 & 7.0432 & 12.1251 & 3.5133 & 12.1251 \\
0.86 & 1.00000 & 1.245 & 0.11233 & 0.28729 & 0.31906
& 25.9840 & 6.8698 & 12.9615 & 3.4268 & 12.9615 \\
0.87 & 1.00000 & 1.245 & 0.10657 & 0.28729 & 0.31906
& 27.7586 & 6.6963 & 13.8467 & 3.3403 & 13.8467 \\
\hline
\end{tabular}%
}
\end{table}

To compare \eqref{eq:classical-ZDE-numerical} with
the corresponding estimate in \cite{Kadiri},
we note that
\[
\log(k_2T)(\log T)^{5-4\sigma}
\asymp
(\log T)^{6-4\sigma},
\]
whereas
\[
(\log(k_{\mathrm{KLN}}T))^{2\sigma}
(\log T)^{5-4\sigma}
\asymp
(\log T)^{5-2\sigma}.
\]
Thus, our estimate saves a factor of
$(\log T)^{2\sigma-1}$ compared with the
corresponding estimate in \cite{Kadiri}. Consequently, the improved arithmetic estimates alone
yield an asymptotically stronger zero-density estimate,
even without using the improved subconvexity bound
in Lemma~\ref{Andrew}.

\subsubsection{Comparison of the two zero-density estimates}
\label{sec:comparison-two-ZDE}

Let $Z_1(\sigma,T)$ and $Z_2(\sigma,T)$ denote the
right-hand sides of \eqref{eq:refined-ZDE-numerical}
and \eqref{eq:classical-ZDE-numerical}, respectively.
Combining the two estimates, we obtain
$
N(\sigma,T)\leq
\min\{Z_1(\sigma,T),Z_2(\sigma,T)\}.$

Although  $A_1$ is considerably
larger than $A_2$, the first estimate benefits from
improvements in the exponent of $T$ and the
logarithmic factor. 
To determine the heights over which the
second estimate is stronger, we  solve for
$Z_1(\sigma,T_0)=Z_2(\sigma,T_0),$ where $T_0\geq H_0,$
retaining the secondary terms in both estimates.
The resulting approximate  heights are
given in Table~\ref{tab:crossover-two-ZDE}.
\vspace{-1em}
\begin{table}[ht]
\centering
\caption{Approximate crossover heights between the
two zero-density estimates.}
\label{tab:crossover-two-ZDE}
\renewcommand{\arraystretch}{1.15}
\begin{tabular}{c|r|r}
\hline
$\sigma_0$ & $\log_{10}T_0$ & $T_0$ \\
\hline
0.60 & 37.5194 & $3.3070\times10^{37}$ \\
0.65 & 37.4516 & $2.8286\times10^{37}$ \\
0.70 & 37.3992 & $2.5073\times10^{37}$ \\
0.75 & 37.3659 & $2.3221\times10^{37}$ \\
0.80 & 37.3171 & $2.0753\times10^{37}$ \\
0.85 & 37.3439 & $2.2073\times10^{37}$ \\
0.86 & 37.3687 & $2.3371\times10^{37}$ \\
0.87 & 37.4043 & $2.5366\times10^{37}$ \\
\hline
\end{tabular}
\end{table}

The numerical comparison indicates that, for each
$\sigma=\sigma_0$ listed in
Table~\ref{tab:crossover-two-ZDE}, the second estimate
is stronger for $H_0\leq T<T_0(\sigma_0)$, whereas
the first estimate is stronger for $T>T_0(\sigma_0)$.
Thus, the two estimates are complementary: the second
provides better bounds over a substantial range of
heights, while the first is asymptotically superior.

\subsection*{Acknowledgements}
We are grateful for helpful discussions with Andrew Fiori, Koichi Kawada, Aleks Simoni\v{c}, and Sebastian Zuniga-Alterman. 

 \end{document}